%% file: main.tex
\documentclass[11pt]{amsart}
\usepackage{amssymb,amsmath,amsthm,amsfonts,mathrsfs}
\usepackage[margin=1in]{geometry}
\usepackage[dvipsnames,table,xcdraw]{xcolor}
\definecolor{darkred}{rgb}{0.7,0,0} 
\newcommand{\defn}[1]{{\color{darkred}\emph{#1}}}
\usepackage{array,booktabs,longtable,enumitem,microtype,needspace}
\usepackage{tikz}
\usepackage[colorlinks = true,
            linkcolor = Fuchsia,
            urlcolor  = ForestGreen,
            citecolor = WildStrawberry,
            anchorcolor = blue]{hyperref}

\usetikzlibrary{arrows.meta}
\usetikzlibrary{decorations.markings,calc}

\usetikzlibrary{arrows,automata}
\usetikzlibrary{decorations.pathmorphing,shapes,decorations.text,shapes.geometric}

\setlist[enumerate]{labelindent=0.25in,leftmargin=*,topsep=3pt,itemsep=3pt}
\setlist[itemize]{leftmargin=*,topsep=3pt,itemsep=3pt}
\allowdisplaybreaks[4]
\makeatletter
\renewcommand{\paragraph}{%
  \@startsection{paragraph}{4}%
  \z@\z@{-\fontdimen2\font}{\normalfont\itshape}}
\g@addto@macro\@adjustvertspacing{%
  \advance\abovedisplayskip by -0.5pt minus 1pt\relax
  \advance\belowdisplayskip by -0.5pt minus 1pt\relax
  \advance\belowdisplayshortskip by -0.5pt minus 0.5pt\relax
}
\@adjustvertspacing

\let\flow@original@thm\@thm
\def\@thm{%
  \if@noskipsec
    \leavevmode\par\nobreak\@nobreaktrue
  \fi
  \flow@original@thm}
\makeatother
\newcommand{\R}{\mathbb R}

\def\Span{\mathsf{span}}
\def\diag{\mathsf{diag}}
\def\dist{\mathsf{dist}}

\DeclareMathOperator{\im}{im}
\DeclareMathOperator{\rank}{rank}

\theoremstyle{definition}
\newtheorem{theorem}{Theorem}[section]
\newtheorem{proposition}[theorem]{Proposition}
\newtheorem{lemma}[theorem]{Lemma}
\newtheorem{corollary}[theorem]{Corollary}
\newtheorem{remark}[theorem]{Remark}
\newtheorem{definition}[theorem]{Definition}
\newtheorem{example}[theorem]{Example}

\usepackage{multicol}
\makeatletter
\let\email@original@setaddresses\@setaddresses
\renewcommand{\@setaddresses}{%
  \Needspace{13\baselineskip}%
  \par\nobreak\begingroup
  \footnotesize
  \begingroup
    \setlength{\parindent}{0pt}%
    \let\email@saved@addresses\addresses
    \def\addresses{%
      \let\author\@gobble
      \let\email\@gobbletwo
      \email@saved@addresses}%
    \email@original@setaddresses
  \endgroup
  \nobreak
  \setlength{\columnsep}{1em}%
  \setlength{\multicolsep}{\smallskipamount}%
  \begin{multicols}{2}[\noindent\emailaddrname\/:]
    \raggedcolumns
    \raggedright
    \setlength{\parskip}{2pt}%
    \interlinepenalty\@M
    \let\author\@gobble
    \let\address\@gobbletwo
    \let\curraddr\@gobbletwo
    \let\urladdr\@gobbletwo
    \def\email##1##2{%
      \@ifnotempty{##2}{%
        \noindent\@ifnotempty{##1}{(\ignorespaces##1\unskip) }%
        {\ttfamily\ignorespaces##2\unskip}\par}}%
    \addresses
  \end{multicols}
  \endgroup
}
\makeatother

\title[Maximizing the shadow of a deformed cube]{Maximizing the shadow of a deformed cube}

\address{Department of Mathematics, Johns Hopkins University, Baltimore, MD 21218, USA}

\author[TA]{Tarana Adukoori}
\email{(T. Adukoori) \href{mailto:tadukoo1@jh.edu}{tadukoo1@jh.edu}}

\author[AA]{Arnav Asher}
\email{(A. Asher) \href{mailto:aasher5@jh.edu}{aasher5@jh.edu}}

\author[DB]{Daanish Bassi}
\email{(D. Bassi) \href{mailto:dbassi1@jh.edu}{dbassi1@jh.edu}}

\author[JB]{Jerome Brown}
\email{(J. Brown) \href{mailto:jbrow394@jh.edu}{jbrow394@jh.edu}}

\author[CD]{Cohen Dickey}
\email{(C. Dickey) \href{mailto:cdickey9@jh.edu}{cdickey9@jh.edu}}

\author[RF]{Reed Fenno}
\email{(R. Fenno) \href{mailto:rfenno2@jhu.edu}{rfenno2@jhu.edu}}

\author[EG]{Enora Grignou}
\email{(E. Grignou) \href{mailto:egrigno1@jh.edu}{egrigno1@jh.edu}}

\author[JG]{Joseph Gruman}
\email{(J. Gruman) \href{mailto:jgruman1@jh.edu}{jgruman1@jh.edu}}

\author[MSI]{Mee Seong Im}
\email{(M.S. Im) \href{mailto:meeseong@jhu.edu}{meeseong@jhu.edu}}

\author[AK]{Amelia Keglovitz}
\email{(A. Keglovitz) \href{mailto:akeglov1@jh.edu}{akeglov1@jh.edu}}

\author[AL]{Ariel Li}
\email{(A. Li) \href{mailto:ali117@jh.edu}{ali117@jh.edu}}

\author[PL]{Patrick Li}
\email{(P. Li) \href{mailto:pli76@jh.edu}{pli76@jh.edu}}

\author[GOS]{German Ortiz Soris}
\email{(G. Ortiz Soris) \href{mailto:gortizs1@jh.edu}{gortizs1@jh.edu}}

\author[RP]{Reba Prabhakhar}
\email{(R. Prabhakhar) \href{mailto:rprabha4@jh.edu}{rprabha4@jh.edu}}

\author[JS]{Jason Shum}
\email{(J. Shum) \href{mailto:jshum3@jh.edu}{jshum3@jh.edu}}

\author[ST]{Stefanos Tedla}
\email{(S. Tedla) \href{mailto:stedla3@jh.edu}{stedla3@jh.edu}}

\author[AU]{Abdulla Ubaydullaev}
\email{(A. Ubaydullaev) \href{mailto:aubaydu1@jh.edu}{aubaydu1@jh.edu}}

\author[RW]{Royce Willis}
\email{(R. Willis) \href{mailto:rwill249@jh.edu}{rwill249@jh.edu}}

\author[AZ]{Alex Zha}
\email{(A. Zha) \href{mailto:azha1@jh.edu}{azha1@jh.edu}}


\hypersetup{pdftitle={Maximizing the shadow of a deformed cube},pdfauthor={Tarana Adukoori, Arnav Asher, Daanish Bassi, Jerome Brown, Cohen Dickey, Reed Fenno, Enora Grignou, Joseph Gruman, Mee Seong Im, Amelia Keglovitz, Ariel Li, Patrick Li, German Ortiz Soris, Reba Prabhakhar, Jason Shum, Stefanos Tedla, Abdulla Ubaydullaev, Royce Willis, Alex Zha}}
\date{\today}

\newenvironment{proofaddition}
  {\par\begingroup}
  {\par\endgroup}

\begin{document}
\begin{abstract}
We consider the deformed cube $[-1,1]^2\times[-\lambda,\lambda]$,
where $\lambda>0$, and determine the projection directions that
maximize the isoperimetric quotient of its orthogonal shadows.
The maximizing unit normals are precisely the eight signed versions
of $(1,1,t_\lambda)/\sqrt{2+t_\lambda^2}$, where $t_\lambda>0$ is unique.
We also find the limiting maximum roundness for very flat and very long
boxes and give numerical bounds relating the loss in roundness to the
squared distance from the nearest maximizing direction.
\end{abstract}

\maketitle
\tableofcontents

\section{Introduction}
\label{section_intro}

The classical planar isoperimetric inequality states that
$4\pi A\leq L^2$ for a region of area $A$ and perimeter $L$,
with equality for a disk. See~\cite[(1.1)]{FMP2008} with $n=2$.
Hurwitz used Fourier series to prove the inequality and characterize
equality in his 1902 paper~\cite{Hurwitz1902}, while Bonnesen obtained
quantitative refinements in 1921~\cite{Bonnesen1921}.
A \defn{deficit} measures the gap from equality in the isoperimetric
inequality. The \defn{normalized perimeter deficit} is the relative
excess of perimeter compared with a disk of the same area.
For $A>0$, it equals
$(L-2\sqrt{\pi A})/(2\sqrt{\pi A})$~\cite[p.~942]{FMP2008}
and is unchanged by scaling.
For two regions of the same positive area, the area lying in precisely
one of them, divided by their common area, is their
\defn{normalized symmetric difference}.
In 2008, Fusco, Maggi, and Pratelli~\cite[Theorem~1.1]{FMP2008}
proved a sharp quantitative inequality, i.e., in the plane, the normalized
perimeter deficit is at least a positive constant times the square
of the smallest normalized symmetric difference between the region
and a disk of the same area.
These results motivate two complementary questions: which
configurations attain equality, and how does the gap from equality
grow as a configuration moves away from them?

Orthogonal projections give us a concrete setting for these questions. Chakerian and Filliman~\cite{ChakerianFilliman1986} studied bounds for the measures of projections of cubes onto subspaces of lower dimension. Finch~\cite{Finch2012} investigated the joint moments of the area and perimeter of random planar projections of regular polytopes, including the cube. The quotient $4\pi A/L^2$ couples these quantities, so maximizing projected area alone does not determine the most efficient shadow. The classical upper bound $1$ also does not identify the best polygonal shadow attainable from a fixed polyhedron.

The restriction to shadows matters since a planar deformation that improves the quotient may no longer be realizable as a projection of the same body. Symmetry of the body alone does not justify averaging projection directions. We thus ask how the directions giving the largest quotient, their symmetry, and the loss under perturbation change when the body is deformed.

We consider
$B_\lambda=[-1,1]^2\times[-\lambda,\lambda]\subset\R^3$,
where $\lambda>0$.
For $u\in S^2=\{v \in \R^3: \|v\|=1\}$, let $P_u$ be the
orthogonal projection onto the plane $H_u=u^\perp$ through
the origin, and let $A_\lambda(u)$ and $L_\lambda(u)$ be the
area and perimeter of $P_u(B_\lambda)$, respectively.
We investigate
\[
R_\lambda(u)=\frac{4\pi A_\lambda(u)}{L_\lambda(u)^2},
\qquad
M(\lambda)=\max_{u\in S^2}R_\lambda(u).
\]
For a fixed $\lambda>0$, a \defn{maximizer}, or
\defn{maximizing direction}, is a unit vector $u_*\in S^2$
such that $R_\lambda(u_*)=M(\lambda)$.
The quotient is unchanged by uniform scaling of the body,
which scales every shadow by the same factor.
The case $\lambda=1$ gives the cube, while $\lambda\to0^+$
and $\lambda\to\infty$ describe increasingly flat and
elongated deformed cubes, respectively.
The opposite unit normals $u$ and $-u$ determine the same
projection plane and the same shadow.

We derive formulas for the area and perimeter of the shadows
and show that every shadow is either a rectangle or a hexagon
(Proposition~\ref{prop_shadow_geometry}).
We classify all rectangular shadows and show that the largest
roundness among them is $\pi/4$, attained precisely by square shadows
(Propositions~\ref{prop_rectangle_sides}
and~\ref{prop_all_square_directions}).
Since $M(\lambda)>\pi/4$ for each $\lambda > 0$, every
maximizing direction produces a hexagonal shadow
(Proposition~\ref{prop_no_rectangles}).

Optimization within the family $u(t)=(1,1,t)/\sqrt{2+t^2}$ gives a unique parameter $t_\lambda>0$, and the signed versions of $u(t_\lambda)$ give all global maximizers for every $\lambda>0$ (Proposition~\ref{prop_unique_symmetric} and Theorem~\ref{thm_global_all_parameters}). A separate averaging inequality strictly improves every nonnegative projection direction with unequal first two coordinates by replacing it with a symmetric direction (Theorem~\ref{thm_stronger_averaging}).

We prove upper and lower bounds for the maximum roundness that show
$M(\lambda)\to\pi/4$ as $\lambda\to0^+$ and
$M(\lambda)\to\pi/(4\sqrt2-2)$ as $\lambda\to\infty$
(Proposition~\ref{prop_flat_bound} and
Theorem~\ref{theorem_long_bound}). We also determine the leading behavior of the maximizing directions in the elongated limit (Corollary~\ref{cor_maximizing_directions}) and show that the shadow in a maximizing direction has six reflection axes at $\lambda=1$ and two otherwise (Section~\ref{subsection_transitions}).

The \defn{shadow deficit} $M(\lambda)-R_\lambda(u)$ measures
the loss in roundness relative to the best shadow of $B_\lambda$.
For each fixed $\lambda>0$, we bound this deficit above and below,
both locally and globally, by positive multiples of the squared
Euclidean distance from $u$ to the set of maximizing directions
$\mathcal U_\lambda$ defined in
Definition~\ref{defn_direction_equivalence}
(Theorem~\ref{thm_general_stability} and
Corollary~\ref{cor_global_stability_proved_ranges}).
For the cube, we determine the leading coefficient of this
deficit and give numerical constants for local and global bounds
(Propositions~\ref{prop_cube_uniform_expansion}
and~\ref{prop_cube_local}, and Theorem~\ref{theorem_cube_global}).
To our knowledge, this expansion and these numerical estimates,
together with the derivation from the cube projection formulas,
are new in this form.

Building on the results established in this paper, Im~\cite{ImSheared2026}
extends the study of maximizing shadows to sheared boxes, obtained
by shifting the top face horizontally relative to the bottom face.
That work uses our classification and local stability of maximizing
directions to analyze the effect of small shears. It also
characterizes the shears that admit a regular hexagonal shadow.

Section~\ref{section_background} develops the projection formulas
and the local and global cube deficit bounds.
In Section~\ref{section_symmetries}, we use symmetry to reduce
the possible directions and classify rectangular shadows.
Section~\ref{section_symmetric_optimization} determines the maximum
roundness among projection directions with first two coordinates equal.
Section~\ref{section_full_optimization} identifies all maximizing
directions.
Finally, Section~\ref{section_limits_geometry_perturbation}
studies the limiting behavior of the deformed cube, the geometry of the deformation of the shadow,
and perturbation estimates for general $\lambda>0$.

\subsection*{Acknowledgments}
The authors thank Erin Rowe, Rita Haag, and Shiarra Mae Tinawin in the Dean's Office of the Krieger School of Arts \& Sciences at Johns Hopkins University for their support. 
M.S. Im was partially supported by Simons Collaboration Award 994328.

\section{Background}
\label{section_background}

Throughout this paper, a \defn{box} means the deformed cube $B_\lambda$.

\subsection{Orthogonal projection}
\label{subsection_projection}

The vectors $e_1,e_2,e_3$ are the standard basis of $\R^3$,
$I$ is the $3 \times 3$ identity matrix, and $\mathsf{conv}(E)$ denotes
the \defn{convex hull} of $E$, the smallest convex set containing $E$.

All norms and distances are Euclidean. The distance between
unit normals $u$ and $v$ is $\|u-v\|$. 
The notation $O(\varepsilon^m)$
denotes an error bounded in absolute value by $C|\varepsilon|^m$ near $0$.
Unless uniformity is asserted, $C$ may depend on fixed parameters.
We write $f\sim g$ when $f/g$ tends to $1$ in the stated limit.

A \defn{projection direction} is a unit vector
$u=(u_1,u_2,u_3)$, so $u_1^2+u_2^2+u_3^2=1$. It is perpendicular
to the plane $H_u = u^\perp = \{v\in\R^3:v\cdot u = 0\}$ containing
the shadow. Orthogonal projection sends each point along a line
parallel to $u$ onto this plane.


For $v\in\R^3$, write its orthogonal projection as $v-tu$. Requiring
this vector to lie in $H_u$ gives
\[
0=u\cdot(v-tu)=u\cdot v-t,
\]
and hence $t=u\cdot v$. Therefore
\begin{equation}
P_uv=v-(u\cdot v)u,
\qquad
P_u=I-uu^{\mathsf T}
=\begin{pmatrix}
1-u_1^2&-u_1u_2&-u_1u_3\\
-u_1u_2&1-u_2^2&-u_2u_3\\
-u_1u_3&-u_2u_3&1-u_3^2
\end{pmatrix}.
\label{eq_projection}
\end{equation}
Since $v-P_uv$ is parallel to $u$, this projection is orthogonal. See Figure~\ref{fig_01}.

\input{fig_01}

\begin{proposition}
\label{prop_projection_properties}
The projection matrix satisfies
\[
\ker P_u = \Span\{u\},\qquad
\im P_u=H_u,\qquad
\rank P_u=2,
\qquad P_u^2=P_u,
\qquad P_u^{\mathsf T}=P_u.
\]
Its eigenvalue $0$ has eigenspace $\Span\{u\}$, and its
eigenvalue $1$ has eigenspace $H_u$. Their multiplicities are $1$ and $2$,
respectively.
\end{proposition}

\begin{proof}
The equation $P_uv=0$ is equivalent to $v=(u\cdot v)u$, and every
multiple of $u$ is mapped to zero by $P_u$. Thus
$\ker P_u=\Span\{u\}$.
Every image vector is perpendicular to $u$, while $P_uw=w$ for every
$w\in H_u$. Thus, the image is $H_u$ and has dimension $2$.
Using $u^{\mathsf T}u=1$, we obtain
\begin{align*}
P_u^2
&=I-2uu^{\mathsf T}+u(u^{\mathsf T}u)u^{\mathsf T}
=I-uu^{\mathsf T}=P_u,\\
P_u^{\mathsf T}
&=I-(uu^{\mathsf T})^{\mathsf T}=I-uu^{\mathsf T}=P_u.
\end{align*}
The orthogonal decomposition
$\R^3=H_u\oplus\Span\{u\}$ gives a basis in which $P_u$
has diagonal matrix $\diag(1,1,0)$, proving the eigenvalue statements.
\end{proof}

Choose an orthonormal basis $a,b$ of $H_u$, and set
\begin{equation}
Q = \begin{pmatrix}
a^{\mathsf T} \\ 
b^{\mathsf T}
\end{pmatrix}.
\label{eqn_planar_Q}
\end{equation}
Then $Qv=(a\cdot v,b\cdot v)$ gives the planar coordinates of $P_uv$.
So,
\begin{equation}
QQ^{\mathsf T}=I_2,\qquad
Q^{\mathsf T}Q=aa^{\mathsf T}+bb^{\mathsf T}=P_u,
\qquad QP_u=Q.
\label{eqn_Q_identities}
\end{equation}
For $v,w\in H_u$, these identities give
\[
(Qv)\cdot(Qw)=v^{\mathsf T}P_uw = v\cdot w.
\]
Thus the restriction of $Q$ to $H_u$ is an isometry onto $\R^2$,
so $Q(B_\lambda)$ has the same lengths, angles, areas, and perimeter
as the shadow. The full map $Q:\R^3\to\R^2$ has kernel
$\Span\{u\}$, as it discards the component along $u$
and provides the coordinates along $a$ and $b$.

To compute the planar coordinates, write $u=(x,y,z)$ and
$\rho=\sqrt{x^2+y^2}$. When $\rho>0$, we may take
\[
a=\frac{(y,-x,0)}{\rho},\qquad
b=\left(\frac{xz}{\rho},\frac{yz}{\rho},-\rho\right).
\]
Their dot products with $u$ and with each other vanish, and their norms
are $1$ since $z^2+\rho^2=1$. In this basis, a vertex of the box has image
\begin{equation}
\label{eqn_Q_proj_eps}
Q(\varepsilon_1,\varepsilon_2,\lambda\varepsilon_3)
=\left(
\frac{y\varepsilon_1-x\varepsilon_2}{\rho},
\frac{z(x\varepsilon_1+y\varepsilon_2)}{\rho}
-\lambda\rho\varepsilon_3
\right),
\qquad \varepsilon_i\in\{-1,1\}.
\end{equation}
When $\rho=0$, the projection plane is spanned by $e_1$ and $e_2$,
so $a=e_1,b=e_2$ suffice.

Let $V_\lambda$ be the set of the eight vertices of the box. Since
$B_\lambda=\mathsf{conv}(V_\lambda)$, linearity gives
\begin{equation}
P_u(B_\lambda)=\mathsf{conv}\bigl(\{P_uv: v\in V_\lambda\}\bigr),\qquad
Q(B_\lambda)=\mathsf{conv}\bigl(\{Qv: v\in V_\lambda\}\bigr).
\label{eqn_vertex_hull}
\end{equation}
To see this, $\sum_v\alpha_vv$, where $\alpha_v\geq0$ and
$\sum_v\alpha_v=1$, maps to $\sum_v\alpha_vQv$, and every convex
combination of the images is obtained in this way. Distinct vertices of the box may project to the same point, and
some vertices may project to points strictly inside the shadow.

An equivalent description using line segments will be useful below. For sets
$K,L\subseteq H_u$, their \defn{Minkowski sum} is
$K + L = \{k+\ell : k\in K,\ \ell\in L\}$. Writing a point of the box as
$s_1e_1+s_2e_2+\lambda s_3e_3$, with $-1\leq s_i\leq1$, gives
\begin{equation}
P_u(B_\lambda)=[-g_1,g_1]+[-g_2,g_2]+[-g_3,g_3],
\quad
g_1=P_ue_1,\quad g_2=P_ue_2,\quad g_3=\lambda P_ue_3.
\label{eqn_segment_sum}
\end{equation}
We call $g_1,g_2,g_3$ in \eqref{eqn_segment_sum} the
\defn{generators of the shadow}.
A finite Minkowski sum of segments is called a \defn{zonotope}. See \cite{Shephard1974} for the geometry of Minkowski sums of line segments.

As an example, let $\lambda=2$ and $u=e_3=(0,0,1)$.
Then $x=y=0$, $z=1$, and $\rho=0$, so
\eqref{eqn_Q_proj_eps} does not apply.
Using $a=e_1$ and $b=e_2$, we have 
\[
P_u=\begin{pmatrix}1&0&0\\0&1&0\\0&0&0\end{pmatrix},
\qquad
Q=\begin{pmatrix}1&0&0\\0&1&0\end{pmatrix},
\qquad
Q(\varepsilon_1,\varepsilon_2,2\varepsilon_3)
=(\varepsilon_1,\varepsilon_2).
\]
The four pairs differing only in the third coordinate have identical
images, whose convex hull is the square $[-1,1]^2$. This shadow occurs
in direction $e_3$ for every $\lambda>0$, since projection discards the
third coordinate.

\subsection{Area, perimeter, and polygonal shadows}
\label{subsection_geometry}

The sum of segments in \eqref{eqn_segment_sum} is a centrally symmetric
polygon with at most three edge directions. The formulas below apply to both hexagonal and rectangular shadows.

\begin{proposition}
\label{prop_shadow_geometry}
For every $\lambda>0$ and $u\in S^2$,
\begin{align}
A_\lambda(u)
&=4\bigl(\lambda|u_1|+\lambda|u_2|+|u_3|\bigr),
\label{eq_area}\\
L_\lambda(u)
&=4\left(\sqrt{1-u_1^2}+\sqrt{1-u_2^2}
+\lambda\sqrt{1-u_3^2}\right).
\label{eqn_perimeter}
\end{align}
The shadow is a hexagon precisely when $u_1u_2u_3\ne0$. Otherwise, it is a
rectangle. Collinear adjacent segments are combined when counting sides.
\end{proposition}

\begin{proof}
We first consider the area, writing $\times$ for the cross product.
Since subtracting multiples of $u$ does not change the scalar
triple product,
\begin{equation}
\bigl(P_ur\times P_us\bigr)\cdot u=(r\times s)\cdot u,
\qquad \mbox{where } r,s\in\R^3.
\label{eqn_projected_determinant}
\end{equation}
For a face of area $F$ with unit outward normal $n$, choose
adjacent edge vectors $r,s$ ordered so that $r\times s = Fn$.
Both projected vectors lie in $H_u$, so their cross product is
parallel to the unit vector $u$. The projected face therefore
has area
\[
\|P_ur\times P_us\|
=\bigl|(P_ur\times P_us)\cdot u\bigr|
=F|n\cdot u|.
\]

To add these projected areas, consider a line parallel to $u$
through a point of the shadow. Its intersection with the box
is a closed segment, possibly a single point. The endpoint
furthest in the positive $u$ direction lies on a face with
$n\cdot u>0$. Conversely, an interior point of such a face is
the last point of its line in the box, since moving further
along $u$ leaves the box. Thus, these face projections cover
the shadow with overlaps only along projected edges, which
have no area.

The two faces perpendicular to $e_i$ have area $4\lambda$
for $i=1,2$ and $4$ for $i=3$. If $u_i\ne0$, precisely one
of the two faces has $n\cdot u>0$. If $u_i=0$, both project
to area zero. Adding the projected areas of these faces gives  \eqref{eq_area}.

For the perimeter, we omit zero generators. For a nonzero
$w\in H_u$, maximizing $w\cdot z$ over the segment sum
\eqref{eqn_segment_sum} selects $g_i$ when $w\cdot g_i>0$,
$-g_i$ when $w\cdot g_i<0$, and the entire segment when
$w\cdot g_i=0$. The maximizing set is a vertex if no dot
product vanishes. Otherwise, it is an edge formed by summing
the segments perpendicular to $w$.

Each group of parallel generators therefore produces two
opposite edges. Each edge has length twice the sum of the
generator lengths in that group, since parallel symmetric
segments add their lengths. Consequently,
\[
L_\lambda(u)=4\bigl(\|g_1\|+\|g_2\|+\|g_3\|\bigr).
\]
Since
\[
\|P_ue_i\|^2=\|e_i-u_iu\|^2=1-u_i^2,
\]
we see that $g_1$, $g_2$, and $g_3$ provide \eqref{eqn_perimeter}.

Finally, \eqref{eqn_projected_determinant} gives
\begin{equation}
g_1\times g_2=u_3u,\qquad
g_1\times g_3=-\lambda u_2u,\qquad
g_2\times g_3=\lambda u_1u.
\label{eqn_generator_cross_products}
\end{equation}
If $u_1u_2u_3\ne0$, the generators have three distinct
directions, so the description of the edge gives six sides.
If $u_k=0$, then $g_k$ is a positive multiple of $e_k$,
while the other generators lie on the line in $H_u$
perpendicular to $e_k$. Their segment sum, together with
$[-g_k,g_k]$, forms a rectangle. Since
\eqref{eq_area} is positive for every unit $u$, the shadow
cannot collapse to a segment or a point.
\end{proof}

Combining the two formulas gives the roundness quotient:
\begin{equation}
R_\lambda(u)=
\frac{\pi\bigl(\lambda|u_1|+\lambda|u_2|+|u_3|\bigr)}
{\left(\sqrt{1-u_1^2}+\sqrt{1-u_2^2}
+\lambda\sqrt{1-u_3^2}\right)^2}.
\label{eqn_R}
\end{equation}
For nonnegative coordinates $u=(x,y,z)$, the numerator is
$\pi(\lambda(x+y)+z)$.

\begin{proposition}
\label{prop_parameter_continuity}
For every $\lambda>0$, the maximum $M(\lambda)$ is attained.
The function $M$ is continuous on $(0,\infty)$.
If $\lambda_n\to\lambda_0>0$ and $u_n$ is a maximizing
direction for $\lambda_n$, every limit point of $u_n$ is
a maximizing direction for $\lambda_0$.
\end{proposition}

\begin{proof}
All terms in the area and perimeter formulas are continuous
on the unit sphere. Moreover,
$\sqrt{1-u_i^2}\geq1-u_i^2$ implies
\[
L_\lambda(u)\geq4\min\{1,\lambda\}
\sum_{i=1}^3(1-u_i^2)=8\min\{1,\lambda\}>0.
\]
Thus $R_\lambda$ is continuous, including at rectangular
directions, and attains its maximum on the compact set $S^2$.

For every compact interval $[a,b]\subset(0,\infty)$, the same
formulas show that the map $(\lambda,u)\mapsto R_\lambda(u)$
is continuous on the compact set $[a,b]\times S^2$ and
therefore uniformly continuous there.
For $\lambda,\mu\in[a,b]$, evaluating $R_\mu$ at a maximizing
direction for $\lambda$ and then interchanging the two
parameters gives
\[
|M(\lambda)-M(\mu)|
\leq\sup_{u\in S^2}|R_\lambda(u)-R_\mu(u)|.
\]
Uniform continuity makes the right hand side tend to zero as
$\mu\to\lambda$ since the difference becomes small for all
directions $u$ simultaneously. Since the interval $[a,b]$
is arbitrary, $M$ is continuous on $(0,\infty)$.

Finally, suppose $u_{n_j}\to u_*$. Since
$\lambda_{n_j}\to\lambda_0$ and the map
$(\lambda,u)\mapsto R_\lambda(u)$ is continuous, we have
\[
R_{\lambda_0}(u_*)
=\lim_{j\rightarrow \infty} R_{\lambda_{n_j}}(u_{n_j})
=\lim_{j\rightarrow \infty} M(\lambda_{n_j})
=M(\lambda_0).
\]
The second equality holds since each $u_{n_j}$ is a
maximizing direction, and the last equality follows from the continuity
of $M$. Thus $u_*$ is a maximizing direction for $\lambda_0$.
\end{proof}

The classical polygonal isoperimetric inequality states that a convex
polygon with $n$ sides, area $A$, and perimeter $L$ satisfies
\[
L^2 \geq 4 n \tan(\pi/n) A,
\]
with equality if and only if the polygon is regular (see
\cite[(4.5)]{ChakerianFilliman1986} and
\cite{Bogosel2023}). Since every shadow has four or six sides,
\begin{equation}
\label{eqn_polygonal_bound}
R_\lambda(u)\leq\frac{\pi}{2\sqrt3},
\qquad \mbox{where }  \lambda>0,\ u\in S^2,
\end{equation}
with equality only for a regular hexagonal shadow. For related
isoperimetric problems for general zonotopes, see \cite{JoosLangi2023}.

\subsection{Maximum roundness of cube shadows}
\label{subsection_cube_maximum}

For $\lambda=1$, the regular hexagonal projection described by
Chakerian and Filliman
\cite[(4.5)--(4.9)]{ChakerianFilliman1986}
attains \eqref{eqn_polygonal_bound}. In our normalization, projection
along $u_0=(1,1,1)/\sqrt3$ gives the shadow in
Figure~\ref{fig_02}, with $A_1(u_0)=4\sqrt3$ and
$L_1(u_0)=4\sqrt6$.
These values also follow from Finch's cube projection formulas
\cite[Section~5, p.~9]{Finch2012}, after doubling the side length.

\input{fig_02}

The proof below identifies every equality direction and provides the
denominator estimate for the global stability bound.

\begin{theorem}
\label{thm_cube_theorem}
The cube maximum and its full set of maximizing unit normals are
\begin{equation}
M(1)=\frac{\pi}{2\sqrt3},\qquad
\mathcal U_1=
\left\{\frac{(\sigma_1,\sigma_2,\sigma_3)}{\sqrt3}:
\sigma_i\in\{-1,1\}\right\}.
\label{eqn_cubemax}
\end{equation}
Thus there are eight maximizing normals, four corresponding projection
planes, and one equivalence class under the symmetries of the cube.
\end{theorem}

\begin{proof}
Set $x=|u_1|$, $y=|u_2|$, $z=|u_3|$, and write
\[
\sigma=x+y+z,\qquad q=xy+xz+yz,\qquad
D=\sqrt{1-x^2}+\sqrt{1-y^2}+\sqrt{1-z^2}.
\]
Since $x^2+y^2+z^2=1$, we have $\sigma^2=1+2q$.
Expanding $D^2$ and applying the triangle inequality in $\R^2$ gives
\begin{equation}\label{eqn_cube_denominator_bound}
\begin{aligned}
D^2
&=2+2\bigl(\|(x,yz)\|+\|(y,xz)\|+\|(z,xy)\|\bigr)\\
&\geq2+2\|(\sigma,q)\|
=2+2(1+q)=\sigma^2+3\geq2\sqrt3\,\sigma.
\end{aligned}
\end{equation}
The last inequality follows from $(\sigma-\sqrt3)^2\geq0$.
Thus \eqref{eqn_R} gives $R_1(u)=\pi\sigma/D^2\leq\pi/(2\sqrt3)$.
Equality provides $\sigma=\sqrt3$. Thus, equality in
$\sigma^2\leq3(x^2+y^2+z^2)=3$ then gives
$x=y=z=1/\sqrt3$. Conversely, substituting $x=y=z=1/\sqrt3$ gives
$R_1(u)=\pi/(2\sqrt3)$. Allowing each coordinate to have either sign gives the eight stated normals.
\end{proof}

\paragraph{Limitation of averaging the first two coordinates.}
Setting the first two coordinates equal while preserving the sum of their squares can decrease the quotient. For example, at $\lambda=1$,
take $u=e_1$ and its averaged direction $w=(1,1,0)/\sqrt2$.
Equation~\eqref{eqn_R} gives
\begin{equation}
\label{eqn_averaging_counterexample}
R_1(u)=\frac{\pi}{4},\qquad
R_1(w)=\frac{\pi\sqrt2}{(1+\sqrt2)^2}<\frac{\pi}{4},
\end{equation}
since $2\sqrt2<3$.

Both $R_1$ and the averaging map
\[
(x,y,z)\mapsto
\left(
\sqrt{\frac{x^2+y^2}{2}},
\sqrt{\frac{x^2+y^2}{2}},
z
\right)
\]
are continuous. Hence the strict inequality persists for unit
normals sufficiently close to $e_1$ and their averaged directions.
If all three coordinates of the normal are positive, then all three
coordinates of its averaged direction are also positive. Both shadows are therefore hexagons by
Proposition~\ref{prop_shadow_geometry}.

\subsection{Quadratic stability at the cube}
\label{subsection_cube_stability}

Indrei and Nurbekyan~\cite[Corollary~1.3]{IndreiNurbekyan2015}
bound the variances of a convex polygon's side lengths and radii
by a constant multiple of its polygonal isoperimetric deficit.
Here, the \defn{radii} are the distances from the vertices to
their barycenter.
Indrei~\cite[Theorem~1.1]{Indrei2016} obtains a related estimate
involving the variance of the radii and the area weighted variance
of the angles between segments from this barycenter to adjacent
vertices.
Their proofs use Taylor expansions near the regular polygon and
Hessian estimates obtained from matrices with cyclic symmetry.

For the cube, we measure error using the distance to the maximizing
set in Theorem~\ref{thm_cube_theorem}:
\[
d_1(u)=\dist(u,\mathcal U_1)
:=\min_{v\in\mathcal U_1}\|u-v\|.
\]

For a hexagonal shadow $P=P_u(B_1)$, the classical
\defn{hexagonal isoperimetric deficit} is
$\delta_6(P)=L_1(u)^2-8\sqrt3\,A_1(u)$.
The shadow deficit is its normalized form:
\[
M(1)-R_1(u)
=\frac{\pi}{2\sqrt3}\,\frac{\delta_6(P)}{L_1(u)^2}.
\]

Set $x_i=|u_i|$ and $f_i=\sqrt{1-x_i^2}$.
The six side lengths $\ell_1,\ldots,\ell_6$ are
$2f_1,2f_2,2f_3$, each occurring twice, with mean
\[
\bar\ell=\frac16\sum_{k=1}^6\ell_k
=\frac23(f_1+f_2+f_3).
\]
Their \defn{side length variance} averages the six squared
differences $(\ell_k-\bar\ell)^2$. We obtain
\begin{align*}
\sigma_s^2(P)
&:=\frac16\sum_{k=1}^6(\ell_k-\bar\ell)^2
=\frac13\sum_{i=1}^3(2f_i-\bar\ell)^2 =\frac49\sum_{i<j}(f_i-f_j)^2  \\ 
&\geq\frac19\sum_{i<j}(x_i^2-x_j^2)^2
=\frac13\sum_i\left(x_i^2-\frac13\right)^2
\geq\frac19\sum_i\left(x_i-\frac1{\sqrt3}\right)^2
=\frac19d_1(u)^2.
\end{align*}
The inequalities use $f_i+f_j\leq2$ and
$x_i+1/\sqrt3\geq1/\sqrt3$, respectively. The last equality
uses the nearest signed diagonal.

By \cite[Corollary~1.3]{IndreiNurbekyan2015},
$\sigma_s^2(P)\leq K_6\delta_6(P)$ for some $K_6>0$.
Together with the Cauchy--Schwarz bound
$L_1(u)^2=16(\sum_i f_i)^2\leq48\sum_i f_i^2=96$,
this gives
\[
M(1)-R_1(u)\geq
\frac{\pi}{1728\sqrt3\,K_6}\,d_1(u)^2.
\]
Continuity extends this bound to rectangular projection directions.
Next, we compute the leading coefficient directly. The numerical
bounds in Section~\ref{subsection_cube_stability-bounds} do not require
determining $K_6$.

\begin{proposition}
\label{prop_cube_uniform_expansion}
The cube deficit has the uniform expansion
\begin{equation}\label{eqn_cube_expansion}
M(1)-R_1(u)=\frac{\pi}{8\sqrt3}\,d_1(u)^2+O(d_1(u)^3)
\qquad\text{as }d_1(u)\longrightarrow0.
\end{equation}
In particular, the limiting deficit per squared distance is the same
for every direction of approach to the maximizing set.
\end{proposition}

\begin{proof}
Since changing coordinate signs leaves $R_1(u)$ and $d_1(u)$
unchanged, it suffices to prove the expansion near 
$u_0=(1,1,1)/\sqrt3$. 
Write
$q=1/\sqrt3$, $u=(q+\delta_1,q+\delta_2,q+\delta_3)$, and
$d=\|u-u_0\|$.  Since both vectors have unit length,
\begin{equation}
\label{eqn_cube_coordinate_identities}
\sum_i\delta_i^2=d^2,\qquad
\sum_i\delta_i=-\frac{\sqrt3}{2}d^2.
\end{equation}
For $f(x)=\sqrt{1-x^2}$,
\[
f(q)=\sqrt{\frac23},\qquad
f'(q)=-\frac1{\sqrt2},\qquad
f''(q)=-\frac{3\sqrt3}{2\sqrt2}.
\]
Taylor's theorem and \eqref{eqn_cube_coordinate_identities} imply
\begin{align*}
T:=\sum_i f(q+\delta_i)
&=\sqrt6-\frac1{\sqrt2}\sum_i\delta_i
-\frac{3\sqrt3}{4\sqrt2}\sum_i\delta_i^2+O(d^3) 
=\sqrt6\left(1-\frac{d^2}{8}+O(d^3)\right).
\end{align*}
This remainder is uniform since  $f'''$ is bounded on a fixed closed
interval about $q$, and $\sum_i|\delta_i|^3\leq d^3$.
The numerator divided by $\pi$ has the expression
\[
\sum_i(q+\delta_i)=\sqrt3\left(1-\frac{d^2}{2}\right).
\]
Substitution into \eqref{eqn_R} gives
\[
R_1(u)=\frac{\pi}{2\sqrt3}
\frac{1-d^2/2}{(1-d^2/8+O(d^3))^2}
=\frac{\pi}{2\sqrt3}\left(1-\frac{d^2}{4}+O(d^3)\right).
\]
The nearest maximizer is $u_0$ in this neighborhood.
We change coordinate signs to obtain the same expansion near the other seven maximizers.
\end{proof}

\begin{example}
Consider an asymmetric perturbation
\[
\gamma(h)=\frac{(1+h,1-h,1)}{\sqrt{3+2h^2}}.
\]
For $|h|<1$, its nearest maximizer is $u_0$, and
\[
d_1(\gamma(h))^2
=2-\frac{2\sqrt3}{\sqrt{3+2h^2}}
=\frac23h^2+O(h^4).
\]
Its deficit follows from \eqref{eqn_cube_expansion}.
\end{example}

\subsection{Local and global cube estimates}
\label{subsection_cube_stability-bounds}

We obtain the following numerical constants for local and global
bounds in terms of $d_1(u)^2$ by quantifying the remainder in
\eqref{eqn_cube_expansion} and using
\eqref{eqn_cube_denominator_bound}.

\begin{proposition}
\label{prop_cube_local}
If $u\in S^2$ and $d_1(u)\leq1/20$, then
\begin{equation}
\label{eqn_cube_local_bounds}
\frac{\pi}{16\sqrt3}\,d_1(u)^2
\leq M(1)-R_1(u)
\leq\frac{3\pi}{16\sqrt3}\,d_1(u)^2.
\end{equation}
\end{proposition}

\begin{proof}
We choose the nearest signed diagonal and change signs so it is $u_0$.
Use the notation of the proof of Proposition~\ref{prop_cube_uniform_expansion}, with $d=d_1(u)\leq1/20$.
Each coordinate lies in $(0,2/3)$, since
$|\delta_i|\leq d$ and $1/\sqrt3+1/20<2/3$.  On this interval,
\[
|f'''(x)|=\frac{3x}{(1-x^2)^{5/2}}
\leq\frac{486}{25\sqrt5}<9.
\]
Taylor's theorem now gives
\[
T=\sqrt6\left(1-\frac{d^2}{8}+e\right),\qquad
|e|\leq\frac{3}{2\sqrt6}\sum_i|\delta_i|^3
\leq\frac58d^3.
\]
Set $w=-d^2/8+e$.  Since $d\leq1/20$,
\[
|e|\leq\frac{d^2}{32},\qquad
|w|\leq\frac5{32}d^2\leq\frac1{2560},\qquad
w^2\leq\frac{d^2}{16384}\leq\frac{d^2}{64}.
\]
The numerator identity in
\eqref{eqn_cube_coordinate_identities} gives
\[
\frac{M(1)-R_1(u)}{M(1)}
=1-\frac{1-d^2/2}{(1+w)^2}
=\frac{d^2/4+2e+w^2}{(1+w)^2}.
\]
The numerator lies between $3d^2/16$ and $21d^2/64$, while
\[
\frac78\leq(1+w)^2\leq\frac32.
\]
Thus, the normalized deficit lies between $d^2/8$ and $3d^2/8$.
Multiplying by $M(1)=\pi/(2\sqrt3)$ proves~\eqref{eqn_cube_local_bounds}.
\end{proof}

\begin{theorem}
\label{theorem_cube_global}
For every $u\in S^2$,
\begin{equation}\label{eqn_cube_global_bounds}
\frac{\pi}{6400\sqrt3}\,d_1(u)^2
\leq M(1)-R_1(u)
\leq\frac{\pi}{4\sqrt3}\,d_1(u)^2.
\end{equation}
\end{theorem}

\begin{proof}
Let $x_i=|u_i|$, $\sigma=x_1+x_2+x_3$, and
$T=\sum_i\sqrt{1-x_i^2}$.  A nearest signed diagonal chooses the
sign of each nonzero coordinate, so
\begin{equation}
\label{eqn_cube_global_distance}
d_1(u)^2=2-\frac{2\sigma}{\sqrt3}.
\end{equation}
By \eqref{eqn_cube_denominator_bound}, $T^2\geq\sigma^2+3$.
Since $\sigma\leq\sqrt3$,
\begin{align*}
M(1)-R_1(u)
&\geq\frac{\pi}{2\sqrt3}-\frac{\pi\sigma}{\sigma^2+3} 
= \frac{\pi(\sigma-\sqrt3)^2}{2\sqrt3(\sigma^2+3)}
\geq\frac{\pi}{16\sqrt3}\,d_1(u)^4.
\end{align*}
For $d_1(u)\geq1/20$, this proves the lower bound in
\eqref{eqn_cube_global_bounds}.  For $d_1(u)\leq1/20$,
Proposition~\ref{prop_cube_local} gives a stronger lower bound.

For the upper bound, the Cauchy--Schwarz inequality gives
\[
T^2\leq3\sum_i(1-x_i^2)=6.
\]
Hence $R_1(u)\geq\pi\sigma/6$, and
\eqref{eqn_cube_global_distance} gives
\[
M(1)-R_1(u)
\leq\frac{\pi(\sqrt3-\sigma)}6
=\frac{\pi}{4\sqrt3}\,d_1(u)^2.
\]
\end{proof}

We do not claim that the constants in \eqref{eqn_cube_global_bounds}
are the best possible.

\begin{remark}
\label{remark_cube_stability_comparison}
The \defn{constrained Hessian} is the Hessian of $R_1$
restricted to the unit sphere. At a maximizing direction,
\eqref{eqn_cube_expansion} gives quadratic coefficient
$-\pi/(8\sqrt3)$ for $R_1$ in orthonormal tangent coordinates.
Differentiating twice therefore gives the Hessian
$-\pi/(4\sqrt3)I_2$.

The chart vectors in \eqref{eqn_chart_tangents} are orthogonal
with squared lengths $2/3$ and $2/9$ at $(0,1)$, so
\begin{equation}
\label{eqn_cube_coordinate_hessian}
\mathsf{Hess}\,H_1(0,1)
=-\frac{\pi}{4\sqrt3}
\begin{pmatrix}2/3&0\\0&2/9\end{pmatrix}
=\begin{pmatrix}-M(1)/3&0\\0&-M(1)/9\end{pmatrix}.
\end{equation}
The unequal entries come from the different lengths of the
coordinate vectors.
\end{remark}

\section{Symmetry of projection directions and classification of rectangular shadows}
\label{section_symmetries}

\subsection{Symmetries of the box}
\label{subsection_symmetry}

A nonzero vector $n$ specifies the same plane as $u=n/\|n\|$, with
projection matrix
\[
P_n=I-\frac{nn^{\mathsf T}}{n^{\mathsf T}n}=P_u.
\]
We therefore normalize nonzero normals before using the formulas for
$A_\lambda$, $L_\lambda$, and $R_\lambda$.

Let $\mathcal G_\lambda$ denote the orthogonal transformations preserving
$B_\lambda$. If $T\in\mathcal G_\lambda$, then
\begin{equation}
P_{Tu}
=I-Tuu^{\mathsf T}T^{\mathsf T}
=TP_uT^{\mathsf T},
\qquad
P_{Tu}(B_\lambda)=T\bigl(P_u(B_\lambda)\bigr).
\label{eqn_projection_equivariance}
\end{equation}
The two shadows are related by an isometry, so
\begin{equation}
A_\lambda(Tu)=A_\lambda(u),\qquad
L_\lambda(Tu)=L_\lambda(u),\qquad
R_\lambda(Tu)=R_\lambda(u).
\label{eqn_symmetry_invariance}
\end{equation}

For $\lambda\ne1$, these transformations are 
\begin{equation}
(u_1,u_2,u_3)\longmapsto
(\eta_1u_1,\eta_2u_2,\eta_3u_3)
\quad\hbox{or}\quad
(\eta_1u_2,\eta_2u_1,\eta_3u_3),
\qquad \mbox{where }
\eta_i\in\{-1,1\}.
\label{eqn_box_symmetry_list}
\end{equation}
There are $16$ such maps. When $\lambda=1$, every coordinate permutation
is also allowed, giving $48$ maps. Every orthogonal symmetry permutes the
faces and therefore their normal directions $\{\pm e_1,\pm e_2,\pm e_3\}$,
so it is a signed permutation
matrix. It preserves the distances of the faces from the origin,
$1,1,\lambda$. When $\lambda\ne1$, it must therefore preserve the third
normal direction. Conversely, each listed signed permutation preserves
the defining coordinate intervals of the box. This includes
rotations about the third axis through multiples of
$\pi/2$ as arbitrary angles do not preserve the square base.

Taking absolute values and interchanging the first two coordinates if
necessary gives every direction a representative in
\begin{equation}
\mathcal D=
\{(x,y,z)\in S^2:x\geq y\geq0,\ z\geq0\}.
\label{eqn_reduced_domain}
\end{equation}
Consequently,
\[
M(\lambda)=\max_{u\in\mathcal D}R_\lambda(u).
\]
For the cube, we may reduce further to $x\geq y\geq z\geq 0$.

Exchanging the third coordinate with another can change the quotient
when $\lambda\ne1$. The axis values give the strict comparison
\begin{equation}
R_\lambda(e_3)-R_\lambda(e_1)
=\frac{\pi(\lambda-1)^2}{4(1+\lambda)^2}>0,
\qquad \mbox{where }
\lambda\ne1.
\label{eqn_third_coordinate_comparison}
\end{equation}
\begin{definition}
\label{defn_direction_equivalence}
Two unit normals $u,v$ are \defn{equivalent up to the symmetries of the box} if
$v=Tu$ for some $T\in\mathcal G_\lambda$. Maximizing directions are
\defn{counted up to symmetry} by counting the equivalence classes in
\[
\mathcal U_\lambda
=\{u\in S^2:R_\lambda(u)=M(\lambda)\}.
\]
\end{definition}
The set $\mathcal U_\lambda$ is nonempty and compact by continuity.
For a direction $u$, its distance to this full set is
\[
\dist(u,\mathcal U_\lambda)
=\min_{v\in\mathcal U_\lambda}\|u-v\|.
\]
This includes every maximizing normal and its opposite, as needed for
the stability estimates.

For $\lambda\ne1$, each equivalence class has precisely one representative
in $\mathcal D$. At the cube, the additional
permutations can identify several points of $\mathcal D$.

Restricting further to $x=y$ requires the comparison in
Section~\ref{section_full_optimization} (see
\eqref{eqn_averaging_counterexample}).

\subsection{Square shadows and exclusion of rectangular maximizers}
\label{subsection_rectangles}

By Proposition~\ref{prop_shadow_geometry}, a shadow is rectangular precisely
when its normal lies in one of the three coordinate planes. The side lengths below
determine its roundness and classify the square shadows.

\begin{proposition}
\label{prop_rectangle_sides}
For a unit normal with $u_k=0$, the rectangle has one pair of sides
parallel to $e_k$ and the other pair perpendicular to $e_k$ in $H_u$.
The corresponding side lengths are:
\begin{center}
\begin{tabular}{c|c|c}
   & length parallel to $e_k$ & length perpendicular to $e_k$  \\
\hline
$u_1 = 0$ & \rule{-3.5pt}{2.5ex} $2$ & $2(|u_3|+\lambda|u_2|)$ \\
$u_2 = 0$ & $2$ & $2(|u_3|+\lambda|u_1|)$ \\
$u_3 = 0$ & $2\lambda$ & $2(|u_1|+|u_2|)$ \\
\end{tabular}
\end{center}
\end{proposition}

\begin{proof}
\displaywidowpenalty=0
If $u_1=0$, an orthonormal basis of $H_u$ is
$e_1,(0,u_3,-u_2)$. Taking dot products with these basis
vectors shows that the projection of $(X,Y,Z)\in B_\lambda$
has planar coordinates
\[
(X,Y,Z)\cdot e_1=X,\qquad
(X,Y,Z)\cdot(0,u_3,-u_2)=u_3Y-u_2Z.
\]
The first varies over $[-1,1]$, and the second independently varies over
$[-(|u_3|+\lambda|u_2|),\,|u_3|+\lambda|u_2|]$, which proves the first
row. Interchanging the first two coordinates proves the second.
If $u_3=0$, use the orthonormal basis $e_3,(u_2,-u_1,0)$. The two
coordinates are
\[
Z,\qquad u_2X-u_1Y,
\]
which independently range over $[-\lambda,\lambda]$ and
$[-(|u_1|+|u_2|),\,|u_1|+|u_2|]$. This proves the third row.
\end{proof}

For rectangular and square shadows, $u_1$ does not need to equal $u_2$.
For example, the unit normal
$u=(4/5,3/5,0)$ gives side lengths $2\lambda$ and $14/5$,
so its shadow is a square when $\lambda=7/5$.

\begin{proposition}
\label{prop_all_square_directions}
The largest quotient among rectangular shadows is $\pi/4$ for every
$\lambda>0$, and equality occurs in the following directions,
each of which produces a square shadow.
We may choose the $\pm$ signs independently.
\begin{enumerate}
\item For every $\lambda>0$, the directions $u=\pm e_3$.
\item For $0<\lambda\leq1$, the directions
\begin{equation}
u=\left(\pm\frac{2\lambda}{1+\lambda^2},\,0,\,
\pm\frac{1-\lambda^2}{1+\lambda^2}\right),
\label{eqn_vertical_square_directions}
\end{equation}
and the directions obtained by interchanging the first two coordinates.
\item For $1\leq\lambda\leq\sqrt2$, let
\[
b_\pm=\frac{\lambda\pm\sqrt{2-\lambda^2}}{2}.
\]
When $u_3 = 0$, the directions that produce square shadows are
\begin{equation}
u=(\pm b_+,\pm b_-,0)
\quad\hbox{and}\quad
u=(\pm b_-,\pm b_+,0).
\label{eqn_horizontal_square_directions}
\end{equation}
\end{enumerate}
\end{proposition}

\begin{proof}
By sign invariance, take all coordinates nonnegative.
For $u=(a,0,c)$, the unit length and square conditions are
\[
a^2+c^2=1,\qquad c+\lambda a=1.
\]
Substituting $c=1-\lambda a$ gives
\[
a\bigl((1+\lambda^2)a-2\lambda\bigr)=0.
\]
The solution $a=0,c=1$ is $e_3$. The other solution is
\[
a=\frac{2\lambda}{1+\lambda^2},\qquad
c=\frac{1-\lambda^2}{1+\lambda^2}.
\]
It is admissible for $0<\lambda\leq1$, since $c\geq0$ is required.
Interchanging the first two coordinates also gives $u_1=0$.

For $u=(a,b,0)$, the corresponding equations are
\[
a^2+b^2=1,\qquad a+b=\lambda.
\]
They imply
\[
ab=\frac{\lambda^2-1}{2},\qquad
(a-b)^2=2-\lambda^2.
\]
Since $a,b\geq0$, these conditions require
$1\leq\lambda\leq\sqrt2$. In this interval, solving
$a+b=\lambda$ and $a-b=\pm\sqrt{2-\lambda^2}$ gives
$(a,b)=(b_+,b_-)$ or $(b_-,b_+)$. Both pairs are nonnegative
and satisfy $a^2+b^2=1$. Allowing all coordinate signs
completes the lists.

Finally, a rectangle with positive side lengths $r,s$ has quotient
\[
\frac{4\pi rs}{(2(r+s))^2}
=\frac{\pi rs}{(r+s)^2}\leq\frac\pi4,
\]
since $(r+s)^2-4rs=(r-s)^2\geq0$. Equality holds precisely when $r=s$. Since the direction
$e_3$ gives a square for every $\lambda>0$, the maximum
among rectangular shadows is $\pi/4$.
\end{proof}

Up to the symmetries of the box, there are two classes of
projection directions that produce square shadows when $0<\lambda<1$ or $1<\lambda\leq\sqrt2$, and one
class when $\lambda=1$ or $\lambda>\sqrt2$.

To show that the best rectangular value is strictly below $M(\lambda)$,
we perturb the vertical direction within the family with the first two coordinates being equal.

\begin{proposition}
\label{prop_no_rectangles}
For every $\lambda>0$,
$M(\lambda) > \frac{\pi}{4}$.
Every maximizing direction has three nonzero coordinates, and its
shadow is a hexagon.
\end{proposition}

\begin{proof}
For $0\leq\varepsilon<1/\sqrt2$, let
$v_\varepsilon
=(\varepsilon,\varepsilon,\sqrt{1-2\varepsilon^2})$.
Equation~\eqref{eqn_R} gives
\begin{equation}
R_\lambda(v_\varepsilon)
=\frac{\pi\bigl(2\lambda\varepsilon+
\sqrt{1-2\varepsilon^2}\bigr)}
{\left(2\sqrt{1-\varepsilon^2}
+\lambda\sqrt2\,\varepsilon\right)^2}.
\label{eqn_axis_perturbation}
\end{equation}
Write its numerator without $\pi$ as $N(\varepsilon)$, and its
unsquared denominator as $D(\varepsilon)$. At the endpoint
$\varepsilon=0$, using derivatives from the right,
\[
N(0)=1,\quad N'(0^+)=2\lambda,
\qquad D(0)=2,\quad D'(0^+)=\lambda\sqrt2.
\]
We use the quotient rule to obtain 
\begin{align}
\left.\frac{d}{d\varepsilon}R_\lambda(v_\varepsilon)
\right|_{0^+}
&=\left.\pi\frac{N'D-2ND'}{D^3}\right|_{0^+}  
=\frac{\pi\lambda}{4}(2-\sqrt2)>0.
\label{align_axis_improvement}
\end{align}
Since $R_\lambda(v_0)=\pi/4$, the definition of a positive right
derivative implies $R_\lambda(v_\varepsilon)>\pi/4$ for every
sufficiently small positive $\varepsilon$. All three coordinates are
then nonzero, so the shadow is hexagonal.
Proposition~\ref{prop_parameter_continuity} shows that the global
maximum is attained, and Proposition~\ref{prop_all_square_directions}
bounds every rectangular shadow by $\pi/4$. Thus, no rectangular
direction can attain $M(\lambda)$.
\end{proof}

If $\lambda_n\to\lambda_0>0$, a sequence of maximizing directions cannot
converge to a rectangular direction, since Proposition~\ref{prop_parameter_continuity}
would make that limit a rectangular maximizer at $\lambda_0$.

\section{Maximization among projection directions with first two coordinates equal}
\label{section_symmetric_optimization}

\subsection{The symmetric family and its stationary equation}
\label{subsection_symmetric_restriction}

Consider the unit normals
\[
u(t)=\frac{(1,1,t)}{\sqrt{2+t^2}},\qquad t\geq0,
\]
together with the limiting normal $e_3$ as $t\to\infty$. The area and
perimeter formulas give
\[
A_\lambda(u(t))=\frac{4(2\lambda+t)}{\sqrt{2+t^2}},\qquad
L_\lambda(u(t))=
\frac{4\bigl(2\sqrt{1+t^2}+\lambda\sqrt2\bigr)}{\sqrt{2+t^2}}.
\]
Thus the roundness in this family is
\begin{equation}
\label{eqn_symmetric_F}
F_\lambda(t):=R_\lambda(u(t))
=\frac{\pi(2\lambda+t)\sqrt{2+t^2}}
{\bigl(2\sqrt{1+t^2}+\lambda\sqrt2\bigr)^2}.
\end{equation}
Its endpoint values satisfy
\begin{equation}
\label{eqn_symmetric_endpoints}
F_\lambda(0)=\frac{\pi\sqrt2\lambda}{(\lambda+\sqrt2)^2},\qquad
\frac\pi4-F_\lambda(0)
=\frac{\pi(\lambda-\sqrt2)^2}{4(\lambda+\sqrt2)^2},\qquad
\lim_{t\to\infty}F_\lambda(t)=\frac\pi4.
\end{equation}

At the finite endpoint,
\[
F_\lambda'(0)=\frac{F_\lambda(0)}{2\lambda}
=\frac{\pi}{\sqrt2(\lambda+\sqrt2)^2}>0.
\]
For $t>0$, write $a(t)=\sqrt{1+t^2}$. Logarithmic differentiation gives
\begin{equation}
\label{eqn_log_derivative}
\frac{F_\lambda'(t)}{F_\lambda(t)}
=\frac1{2\lambda+t}+\frac{t}{2+t^2}
-\frac{4t}{a(t)\bigl(2a(t)+\lambda\sqrt2\bigr)}.
\end{equation}
Define
\begin{equation}
\label{eqn_stationary_Q}
\begin{split}
b(t)&=\frac{\sqrt2(t^2+3)}{a(t)}-t-\frac1t,
\qquad c(t)=\frac{\sqrt2}{t\,a(t)}, 
\qquad 
Q_\lambda(t) = \lambda^2-b(t)\lambda+c(t).
\end{split}
\end{equation}
Combining the terms in \eqref{eqn_log_derivative} gives
\begin{equation}
\label{eqn_derivative_sign}
\frac{F_\lambda'(t)}{F_\lambda(t)}
=\frac{2\sqrt2\,t\,Q_\lambda(t)}
{(2\lambda+t)(2+t^2)\bigl(2a(t)+\lambda\sqrt2\bigr)}.
\end{equation}
For fixed $\lambda>0$, a \defn{stationary point} of $F_\lambda$ is
a value $t>0$ such that $F_\lambda'(t)=0$.
We call $F_\lambda'(t)=0$ the \defn{stationary equation}.
An interior maximum must satisfy this equation, although a stationary
point is not necessarily a maximum.
Every factor outside $Q_\lambda(t)$ in
\eqref{eqn_derivative_sign} is positive, so the stationary equation
is equivalent to $Q_\lambda(t)=0$, or, equivalently,
\begin{equation}
\label{eqn_stationary_equation}
\begin{split}
E(t,\lambda)
&:=\sqrt2\,t\sqrt{1+t^2}\,\lambda^2
+\bigl(\sqrt2(1+t^2)^{3/2}-2t(t^2+3)\bigr)\lambda+2\\
&=\sqrt2\,t\sqrt{1+t^2}\,Q_\lambda(t)=0.
\end{split}
\end{equation}

\subsection{Unique nondegenerate maximum}
\label{subsection_symmetric_uniqueness}

A maximum of $F_\lambda$ is \defn{nondegenerate} if
$F_\lambda''$ is strictly negative at its maximizing parameter.

\begin{proposition}
\label{prop_unique_symmetric}
For every $\lambda>0$, there is precisely one stationary point
$t_\lambda>0$ for $F_\lambda$. It satisfies
\[
t_\lambda\geq1,\qquad t_\lambda=1\ \Longleftrightarrow\ \lambda=1,
\]
and
\[
F_\lambda'(t)>0,\qquad 0\leq t<t_\lambda,\qquad
F_\lambda'(t)<0,\qquad t>t_\lambda.
\]
Thus $u(t_\lambda)$ is the unique maximizer in the nonnegative
symmetric family, including its limiting direction, and
$F_\lambda(t_\lambda)>\pi/4$. Moreover,
$Q_\lambda'(t_\lambda)<0$ and $F_\lambda''(t_\lambda)<0$.
\end{proposition}

\begin{proof}
Set
\[
k(t)=a(t)^3-\sqrt2\,t^3.
\]
We differentiate to obtain
\begin{align}
c'(t)&=-\frac{\sqrt2(1+2t^2)}{t^2a(t)^3}<0,
\qquad
b'(t)=-\frac{(t^2-1)k(t)}{t^2a(t)^3},
\label{eqn_coefficient_derivatives}\\
Q_\lambda'(t)
&=\frac{\lambda(t^2-1)k(t)-\sqrt2(1+2t^2)}{t^2a(t)^3}.
\label{eqn_Q_derivative}
\end{align}
Since
\[
k'(t)=3t\bigl(a(t)-\sqrt2\,t\bigr),
\]
the function $k$ increases from $k(0)=1$ to $k(1)=\sqrt2$,
then decreases strictly to $-\infty$. Let $\tau>1$ be its unique
zero. Then $k(t)>0$ for $0\leq t<\tau$, and
$k(t)\leq\sqrt2$ for every $t\geq1$.

For $0<t<1$, \eqref{eqn_coefficient_derivatives} gives
$b'(t)>0$ and $c'(t)<0$, so $b(t)<b(1)=2$ and $c(t)>c(1)=1$. Hence
\[
Q_\lambda(t)=\lambda^2-b(t)\lambda+c(t)
>\lambda^2-2\lambda+1=(\lambda-1)^2\geq0.
\]
At $t=1$, $Q_\lambda(1)=(\lambda-1)^2$. As $t\to\infty$,
\[
\frac{b(t)}t\longrightarrow\sqrt2-1>0,
\qquad c(t)\longrightarrow0,
\]
so $Q_\lambda(t)\to-\infty$ for each fixed $\lambda>0$.

If $0<\lambda\leq2$, then for $t\geq1$ the numerator in
\eqref{eqn_Q_derivative} satisfies
\[
\lambda(t^2-1)k(t)-\sqrt2(1+2t^2)
\leq2\sqrt2(t^2-1)-\sqrt2(1+2t^2)
=-3\sqrt2<0.
\]
Hence $Q_\lambda$ decreases strictly on $[1,\infty)$ from a
nonnegative value to $-\infty$, and has precisely one zero there.

If $\lambda>2$, then $b'\leq0$ on $[1,\tau]$ gives $b(t)\leq2$.
Therefore
\[
Q_\lambda(t)\geq\lambda(\lambda-2)+c(t)>0,
\qquad 1\leq t\leq\tau.
\]
For $t\geq\tau$, we have $k(t)\leq0$, and
\eqref{eqn_Q_derivative} gives $Q_\lambda'(t)<0$. Thus in this
case the unique zero lies beyond $\tau$.

In both cases, $Q_\lambda$ has negative derivative at its zero,
is positive before it, and negative afterward.
Equation \eqref{eqn_derivative_sign} gives the asserted signs of
$F_\lambda'$. Thus $F_\lambda$ decreases strictly from its maximum to
the limit $\pi/4$, so the maximum is strictly greater than $\pi/4$.
Finally, differentiating \eqref{eqn_derivative_sign} at its zero gives
\begin{equation}
\label{eqn_negative_second}
F_\lambda''(t_\lambda)
=\frac{2\sqrt2\,t_\lambda F_\lambda(t_\lambda)
Q_\lambda'(t_\lambda)}
{(2\lambda+t_\lambda)(2+t_\lambda^2)
\bigl(2\sqrt{1 + t_\lambda^2}+\lambda\sqrt2\bigr)}<0.
\end{equation}
\end{proof}

\subsection{Maximizing directions and maximum roundness for different heights}
\label{subsection_symmetric_dependence}

In this section, we apply the implicit function theorem to the equation
$Q_\lambda(t)=0$, using the nonzero derivative
$Q_\lambda'(t_\lambda)$. The uniqueness of the zero makes
$t_\lambda$ a smooth function of $\lambda>0$. Differentiating
$Q_\lambda(t_\lambda)=0$ with respect to $\lambda$ gives
\begin{equation}
\label{eqn_parameter_derivative}
\frac{dt_\lambda}{d\lambda}
=-\frac{2\lambda-b(t_\lambda)}{Q_\lambda'(t_\lambda)},
\end{equation}
where $b$ is defined in~\eqref{eqn_stationary_Q}.
For fixed $t>1$, Proposition~\ref{prop_unique_symmetric} gives
$Q_1(t)<0$, whereas $Q_0(t)=c(t)>0$. The quadratic
$\mu\mapsto Q_\mu(t)$  has two positive roots
$\mu_-(t)<1<\mu_+(t)$. Its derivative with respect to $\mu$ is
negative at the smaller root and positive at the larger root.
Since $Q_\lambda'(t_\lambda)<0$,
\eqref{eqn_parameter_derivative} shows that
$dt_\lambda/d\lambda$ has the same sign as
$2\lambda - b(t_\lambda)$. Therefore,
\begin{equation}
\label{eqn_parameter_monotonicity}
\frac{dt_\lambda}{d\lambda}<0,\qquad
\text{for }0<\lambda<1,
\qquad
\quad
\frac{dt_\lambda}{d\lambda}>0,\qquad
\text{for }\lambda>1.
\end{equation}
At $(t,\lambda)=(1,1)$, the relevant partial derivatives are
$\partial_tQ=-3/2$, $\partial_\lambda Q=0$, and
$\partial_{\lambda\lambda}Q=2$. Twice differentiating the stationary
equation thus gives
\begin{equation}
\label{eqn_near_cube_parameter}
t_1'=0,\qquad t_1''=\frac43,\qquad
t_\lambda=1+\frac23(\lambda-1)^2+O((\lambda-1)^3).
\end{equation}

The maximizing parameter $t_\lambda$ tends to infinity as
$\lambda\to0^+$ and as $\lambda\to\infty$.
To prove this, suppose that a bounded subsequence exists in
either limit. Since $t_\lambda\geq1$, we may pass to a further
subsequence with $t_\lambda\to t_*\geq1$.
If $\lambda\to0^+$, taking the limit in
$Q_\lambda(t_\lambda)=0$ gives $c(t_*)=0$,
contradicting $c(t_*)>0$.
If $\lambda\to\infty$, dividing $Q_\lambda(t_\lambda)=0$
by $\lambda^2$ gives
\[
1-\frac{b(t_\lambda)}{\lambda}
+\frac{c(t_\lambda)}{\lambda^2}=0.
\]
Along this subsequence, $b(t_\lambda)$ and $c(t_\lambda)$
remain bounded, so the left hand side tends to $1$,
again contradicting the equation.

To determine the growth rates of $t_\lambda$, divide
\eqref{eqn_stationary_equation} by $\lambda t_\lambda^3$.
Writing $t=t_\lambda$ temporarily gives
\[
\frac{\sqrt2\sqrt{1+t^2}}{t}\,\frac{\lambda}{t}
+\sqrt2\left(\frac{\sqrt{1+t^2}}{t}\right)^3
-2\left(1+\frac3{t^2}\right)
+\frac2{\lambda t^3}=0.
\]
For 
$\lambda\to0^+$, the first term tends to zero, and for
$\lambda\to\infty$, the last term tends to zero. It follows that 
\begin{align}
\lambda t_\lambda^3&\longrightarrow2+\sqrt2,\qquad
t_\lambda\sim\left(\frac{2+\sqrt2}{\lambda}\right)^{1/3},
&& \mbox{for } \lambda\to 0^+, 
\label{eqn_flat_t}\\
\frac{t_\lambda}{\lambda}&\longrightarrow 1 + \sqrt 2, 
&& \mbox{for }\lambda\to\infty.\label{eqn_long_t}
\end{align}
Section~\ref{subsec_extreme_limits} gives uniform bounds proving
the corresponding limits of $M(\lambda)$.

\begin{lemma}
\label{lemma_symmetric_ceiling}
For $\lambda>0$ and $t\geq0$,
\[
F_\lambda(t)\leq\frac\pi{2\sqrt3},
\]
with equality if and only if $\lambda=t=1$.
\end{lemma}
\begin{proof}
The bound follows from \eqref{eqn_polygonal_bound}.
Equality requires a regular hexagon, so $t>0$. The generators
in \eqref{eqn_segment_sum} satisfy
\[
\|g_1\|^2=\|g_2\|^2=\frac{1+t^2}{2+t^2},\qquad
g_1\cdot g_2=-\frac1{2+t^2},\qquad
\|g_3\|^2=\frac{2\lambda^2}{2+t^2}.
\]
In a regular hexagon, the smaller angle between two nonparallel
edge lines is $\pi/3$, so
\[
\frac{|g_1\cdot g_2|}{\|g_1\|\|g_2\|}
=\frac1{1+t^2}=\frac12.
\]
Thus $t=1$, and equal edge lengths give $\lambda=1$.
Conversely, we see that $\lambda=t=1$ gives equality by Theorem~\ref{thm_cube_theorem}.
\end{proof}

Proposition~\ref{prop_unique_symmetric} gives a bisection procedure. That is, 
for $\lambda\ne1$, start at $t=1$, increase the upper endpoint
until $Q_\lambda$ is negative, then bisect to approximate the unique
zero (see the table below):
\begin{center}
\begin{tabular}{c | c| c| c}
$\lambda$ & $t_\lambda$ & $F_\lambda(t_\lambda)$ & $u(t_\lambda)$\\
\hline
$1/2$ & \rule{0pt}{2.5ex} $1.212045$ & $0.873341$ & $(0.5369,0.5369,0.6507)$\\
$1$ & $1$ & $\pi/(2\sqrt3)\approx0.906900$ & $(0.5774,0.5774,0.5774)$\\
$2$ & $3.173356$ & $0.870674$ & $(0.2878,0.2878,0.9134)$ \\
\end{tabular}
\end{center}
By Theorem~\ref{thm_global_all_parameters}, the table gives
$F_\lambda(t_\lambda)=M(\lambda)$, the maximum roundness over all
projection directions, and a maximizing direction $u(t_\lambda)$.

\section{Maximizing among all projection directions}
\label{section_full_optimization}

\subsection{Asymmetric coordinates and global comparisons}
\label{subsection_asymmetric_coordinates}

To vary the directions near the symmetric family, use the chart
\begin{equation}
\label{eqn_chart}
v(s,t)=\frac{(1+s,1-s,t)}{\sqrt{2+2s^2+t^2}},
\qquad 
\mbox{where }
|s|<1,\quad t>0.
\end{equation}
For a positive unit normal $(x,y,z)$, its parameters are
\begin{equation}
\label{eqn_chart_inverse}
s=\frac{x-y}{x+y},\qquad t=\frac{2z}{x+y}.
\end{equation}
Thus $0\leq s<1$ covers all positive directions after interchange of
the first two coordinates. Substitution in the area and perimeter
formulas gives
\begin{equation}
\label{eqn_full_objective}
H_\lambda(s,t):=R_\lambda(v(s,t))
=\frac{\pi(2\lambda+t)\sqrt{2+2s^2+t^2}}
{\left(\sqrt{(1-s)^2+t^2}+\sqrt{(1+s)^2+t^2}
+\lambda\sqrt{2+2s^2}\right)^2}.
\end{equation}

The formula is smooth for $t>0$ and extends smoothly in $s$ to $t=0$
for $|s|<1$. In particular,
\[
H_\lambda(0,t)=F_\lambda(t),\qquad
H_\lambda(-s,t)=H_\lambda(s,t).
\]

Write $S(\lambda)=F_\lambda(t_\lambda)$. Since rectangular directions
cannot maximize, it remains to prove
\begin{equation}
\label{eqn_global_comparison}
H_\lambda(s,t)\leq S(\lambda),
\qquad  \mbox{where } 0\leq s < 1, \quad
t > 0.
\end{equation}
We must also show that equality holds only at $(s,t)=(0,t_\lambda)$.

\subsection{The Hessian at the symmetric maximizing direction}
\label{subsection_local_hessian}

Fix $\lambda>0$ and $t>0$, and abbreviate
$a=\sqrt{1+t^2}$ and $B=2a+\lambda\sqrt2$. As $s\to0$,
\begin{align*}
\sqrt{2+2s^2+t^2}
&=\sqrt{2+t^2}\left(1+\frac{s^2}{2+t^2}+O(s^4)\right),\\
\sqrt{(1-s)^2+t^2}+\sqrt{(1+s)^2+t^2}
&=2a+\frac{t^2}{a^3}s^2+O(s^4),\\
\lambda\sqrt{2+2s^2}
&=\lambda\sqrt2+\frac{\lambda}{\sqrt2}s^2+O(s^4).
\end{align*}
For $g(s)=\sqrt{(1+s)^2+t^2}$, differentiation with respect
to $s$ gives $g''(0)=t^2/a^3$. The two square roots are
$g(s)$ and $g(-s)$, so their odd Taylor terms cancel.
Their quadratic terms add to
$2\cdot\frac12g''(0)s^2=(t^2/a^3)s^2$. Expanding the
reciprocal square in \eqref{eqn_full_objective} gives
\begin{equation}
\label{eqn_transverse_expansion}
H_\lambda(s,t) = F_\lambda(t)
\left(1 + \eta_\lambda(t)s^2+O(s^4)\right),
\end{equation}
where
\begin{align}
\eta_\lambda(t)
&=\frac1{2+t^2}
-\frac{2\bigl(t^2/(1+t^2)^{3/2}+\lambda/\sqrt2\bigr)}
{2\sqrt{1+t^2}+\lambda\sqrt2}  
= \frac{2-\lambda\sqrt2(1+t^2)^{5/2}}
{(1+t^2)^{3/2}(2+t^2)
\bigl(2\sqrt{1+t^2}+\lambda\sqrt2\bigr)}.
\label{eqn_transverse_coefficient}
\end{align}
Thus
\begin{equation}
\label{eqn_transverse_second}
H_{\lambda,ss}(0,t)=2F_\lambda(t)\eta_\lambda(t),\qquad
\eta_\lambda(t)<0
\ \Longleftrightarrow\
\lambda>\ell(t):=\frac{\sqrt2}{(1+t^2)^{5/2}}.
\end{equation}
We now show that this sign is negative at $t=t_\lambda$.

\begin{proposition}
\label{prop_local_maximum_all_lambda}
For every $\lambda>0$, the symmetric maximizer
$u_\lambda=u(t_\lambda)$ is a nondegenerate strict local maximum of
$R_\lambda$ on the unit sphere. In particular,
\begin{equation}
\label{eqn_negative_transverse}
\eta_\lambda(t_\lambda)<0,\qquad
H_{\lambda,ss}(0,t_\lambda)
=2S(\lambda)\eta_\lambda(t_\lambda)<0.
\end{equation}
\end{proposition}

\begin{proof}
We first prove $\lambda>\ell(t_\lambda)$.
For $\lambda=1$, this follows from $t_1=1$ and $\ell(1)=1/4$.
Otherwise, $t_\lambda>1$ by Proposition~\ref{prop_unique_symmetric}.
For $t>1$, Section~\ref{subsection_symmetric_dependence} and
\eqref{eqn_stationary_equation} show that $E(t,\mu)$ is a
quadratic in $\mu$ with positive leading coefficient and roots
$\mu_-(t)<1<\mu_+(t)$.

Writing $r=1+t^2\geq2$, we obtain
\begin{align*}
E(t,\ell(t))
&=\sqrt2\,t\sqrt r\,\ell(t)^2
+ 2+\frac2r-\frac{2\sqrt2\,t(r+2)}{r^{5/2}} 
> 2+\frac2r-\frac{2\sqrt2(r+2)}{r^2}\\
&=\frac{2\bigl(r^2+(1-\sqrt2)r-2\sqrt2\bigr)}{r^2}>0.
\end{align*}
The first strict inequality uses $t<\sqrt r$ and the positive
quadratic term. The last follows since 
$p(r)=r^2+(1-\sqrt2)r-2\sqrt2$ is increasing for $r\geq2$
and $p(2)=6-4\sqrt2>0$.
Since
\[
0<\ell(t)\leq\frac14<1<\mu_+(t),
\]
the inequality $E(t,\ell(t))>0$ forces $\ell(t)<\mu_-(t)$.
At $t=t_\lambda$, $\lambda$ is one of the roots, so
$\lambda>\ell(t_\lambda)$, proving
\eqref{eqn_negative_transverse}.

To apply the second derivative test on the sphere, let
$d=\sqrt{2+t_\lambda^2}$. The chart derivatives at
$(0,t_\lambda)$ are
\begin{equation}
\label{eqn_chart_tangents}
v_s=\frac{(1,-1,0)}d,\qquad
v_t=\frac{(-t_\lambda,-t_\lambda,2)}{d^3}.
\end{equation}
These nonzero, perpendicular vectors form a basis of the tangent
plane. Differentiating $H_\lambda(-s,t)=H_\lambda(s,t)$
with respect to $s$ at zero gives $H_{\lambda,s}(0,t)=0$
for every $t>0$. Differentiating this identity in $t$ gives
$H_{\lambda,st}(0,t)=0$.
Also, $H_\lambda(0,t)=F_\lambda(t)$ implies
$H_{\lambda,t}(0,t_\lambda)=F_\lambda'(t_\lambda)=0$.
Thus $(0,t_\lambda)$ is a stationary point with Hessian
\begin{equation}
\label{eqn_full_hessian}
\mathsf{Hess}\,H_\lambda(0,t_\lambda)
=
\begin{pmatrix}
2S(\lambda)\eta_\lambda(t_\lambda)&0\\
0&F_\lambda''(t_\lambda)
\end{pmatrix}.
\end{equation}
Both diagonal entries are negative by
\eqref{eqn_negative_transverse} and \eqref{eqn_negative_second},
so the Hessian is negative definite.
The second derivative test proves the proposition.
\end{proof}

Section~\ref{subsection_deformed_stability} uses this local quadratic behavior.

\subsection{Maximizing directions for every positive parameter}
\label{subsection_global_ranges}

\begin{proofaddition}
For $H_\lambda$, a stationary point is a pair $(s,t)$ at which
$H_{\lambda,s}(s,t)=H_{\lambda,t}(s,t)=0$.

\begin{proposition}
\label{prop_no_asymmetric_stationary}
For every $\lambda>0$,
\begin{equation}
\label{eqn_stationary_implication}
H_{\lambda,s}(s,t)=0
\quad\Longrightarrow\quad
H_{\lambda,t}(s,t)>0
\qquad \mbox{for } 0 < s < 1, \quad t > 0.
\end{equation}
\end{proposition}

Proposition~\ref{prop_no_asymmetric_stationary} shows a direction with three positive coordinates and
unequal first two coordinates cannot be a stationary point of
$R_\lambda$.

\begin{proof}
Fix $\lambda>0$ and a point with $0<s<1$, $t>0$. To simplify the
square roots, let
\[
A_\pm=\sqrt{(1\pm s)^2+t^2},\quad
d=s^2,\quad a=t^2,\quad
k=\frac{(A_++A_-)^2}{4},\quad j=k-1.
\]
Since $A_++A_->2$, we have $k>1$ and $j>0$.
The identities $A_+^2-A_-^2=4s$ and $A_++A_-=2\sqrt k$ give
\begin{equation}
\label{rev_radical_substitution}
a=\frac{j(k-d)}k,\qquad
A_+A_-=\frac{k^2-d}{k},\qquad
\rho=\sqrt{2+2d},\quad n^2=2+2d+a.
\end{equation}
To verify the first identity, note that $A_+-A_-=2s/\sqrt k$.
The sum of their squares gives $1+d+a=k+d/k$,
which rearranges to $a=j(k-d)/k$. 
Let $T=A_++A_-=2\sqrt k$ and $D=T+\lambda\rho$.
Differentiating the radicals, or the first identity in
\eqref{rev_radical_substitution}, gives
\begin{equation}
\label{eqn_radical_derivatives}
T_s=\frac{2s\sqrt k\,j}{k^2-d},\qquad
T_t=\frac{2t k^{3/2}}{k^2-d}.
\end{equation}
From $H_\lambda=\pi(2\lambda+t)n/D^2$,
\[
\frac{H_{\lambda,s}}{H_\lambda}
=\frac{2s}{n^2}-\frac{2(T_s+2\lambda s/\rho)}D.
\]
When this derivative is zero, \eqref{eqn_radical_derivatives}
gives a linear equation for $\lambda$. Solving it gives
\begin{equation}
\label{eqn_critical_lambda}
\lambda=\frac{\sqrt{2k(1+d)}\,(k-Cd)}{k^4-d^2},
\qquad C=j^2+3j+1=k^2+k-1.
\end{equation}
The denominators and $\lambda$ are positive, so
\begin{equation}
\label{eqn_critical_domain}
0<d<\frac{k}{C}<1.
\end{equation}
The last inequality follows from $C-k=j(j+2)>0$.

Define
\[
B=k+\frac dk=1+d+a,\qquad
\kappa=k^2-k+1-kd,\qquad
U=C+(k+2)d.
\]
Here $B,U>0$ and $\kappa>(k-1)^2>0$ since $d<1$.
We first differentiate in $t$ with $\lambda$ fixed:
\[
\frac{H_{\lambda,t}}{H_\lambda}
=\frac1{2\lambda+t}+\frac{t}{n^2}-\frac{2T_t}D.
\]
Now substitute \eqref{eqn_critical_lambda}, obtaining
\[
D=\frac{2n^2\sqrt k\,\kappa}{(k^2-d)B},\qquad
2kB-\kappa=U,\qquad
n^2\kappa-aU=2B(1-d).
\]
Therefore
\begin{equation}
\label{eqn_critical_t_derivative}
\frac{H_{\lambda,t}}{H_\lambda}
=\frac1{2\lambda+t}-\frac{tU}{n^2\kappa}
=\frac{2\bigl(B(1-d)-\lambda tU\bigr)}
{(2\lambda+t)n^2\kappa}.
\end{equation}

Substituting \eqref{eqn_critical_lambda} and $t^2=j(k-d)/k$ shows that the
numerator is positive precisely when
\begin{equation}
\label{eqn_positive_stationary_comparison}
\begin{split}
&(k^2-d)(k^2+d)^2(1-d) 
> k\sqrt{2j(1+d)(k-d)}\,(k-Cd)\bigl(C+(j+3)d\bigr).
\end{split}
\end{equation}
Both sides are positive on \eqref{eqn_critical_domain}, so squaring
preserves the inequality. Define their difference of squares by
\begin{equation}
\label{eqn_polynomial_derivation}
\begin{split}
\mathcal P(j,d)&=(k^2-d)^2(k^2+d)^4(1-d)^2
- 2jk^2(1+d)(k-d)(k-Cd)^2\bigl(C+(j+3)d\bigr)^2.
\end{split}
\end{equation}
\paragraph{Polynomial derivation of the inequality.}
To complete the proof of Proposition~\ref{prop_no_asymmetric_stationary}, we prove
$\mathcal P(j,d)>0$ for $j>0$ and $0\leq d<k/C$. The substitution
below changes this interval for $d$ into $h\geq0$:
\[
h=\frac{Cd}{k-Cd}\geq0,\qquad
d=\frac{kh}{C(1+h)},\qquad E=j^3+4j^2+4j+2.
\]
Expanding \eqref{eqn_polynomial_derivation} gives
\begin{equation}
\label{eqn_positive_coefficient_identity}
(C(1+h))^8\mathcal P\left(j,\frac{kh}{C(1+h)}\right)
=\sum_{i=0}^8 f_i(j)p_i(j)h^i,
\end{equation}
where
\[
\begin{array}[t]{c|l}
i& f_i(j)\\ \hline
0& \rule{0pt}{2.5ex}k^5 C^8\\
1& 2k^5C^7\\
2& k^5C^6\\
3& 2k^5C^5\\
4& k^5(j+2)C^4
\end{array}
\quad\qquad\qquad\qquad
\begin{array}[t]{c|l}
i&f_i(j)\\ \hline
5&\rule{0pt}{2.5ex}2jk^5(j+2)^2C^3E\\
6&j^2k^5(j+2)^3C^2E^2\\
7&2j^3k^6(j+2)^4CE^3\\
8&j^4k^6(j+2)^6E^4
\end{array}
\]
The table below specifies the polynomials $p_i(j)$ in
\eqref{eqn_positive_coefficient_identity}. Each row $(c_0,\ldots,c_m)$
lists the coefficients of $1,j,j^2,\ldots,j^m$, meaning
$p_i(j)=c_0+c_1j+ \ldots +c_mj^m$.
\begingroup
\small
\setlength{\LTpre}{6pt}
\setlength{\LTpost}{6pt}
\begin{longtable}{@{}c | p{0.89\linewidth}@{}}
$i$ & coefficients of $p_i(j)$ in increasing order of powers of $j$\\
\hline
\endhead
0 \rule{-3pt}{2.5ex} & 
$(1,\allowbreak 5,\allowbreak 9,\allowbreak 13,\allowbreak 23,\allowbreak 19,\allowbreak 7,\allowbreak 1)$\\[3pt]
1 & $(4,\allowbreak 26,\allowbreak 78,\allowbreak 166,\allowbreak 294,\allowbreak 406,\allowbreak 338,\allowbreak 158,\allowbreak 39,\allowbreak 4)$\\[3pt]
2 & $(24,\allowbreak 206,\allowbreak 892,\allowbreak 2636,\allowbreak 6023,\allowbreak 10423,\allowbreak 12958,\allowbreak 10768,\allowbreak 5743,\allowbreak 1889,\allowbreak 350,\allowbreak 28)$\\[3pt]
3 & $(16,\allowbreak 198,\allowbreak 1201,\allowbreak 4874,\allowbreak 14420,\allowbreak 31676,\allowbreak 51107,\allowbreak 59781,\allowbreak 49719,\allowbreak 28814,\allowbreak 11332,\allowbreak 2881,\allowbreak 427,\allowbreak 28)$\\[3pt]
4 & $(8,\allowbreak 180,\allowbreak 1608,\allowbreak 8734,\allowbreak 32310,\allowbreak 84964,\allowbreak 162264,\allowbreak 226910,\allowbreak 232346,\allowbreak 172473,\allowbreak 91155,\allowbreak 33295,\allowbreak 7965,\allowbreak 1120,\allowbreak 70)$\\[3pt]
5 & $(8,\allowbreak 126,\allowbreak 842,\allowbreak 3284,\allowbreak 8223,\allowbreak 13792,\allowbreak 15735,\allowbreak 12102,\allowbreak 6142,\allowbreak 1964,\allowbreak 357,\allowbreak 28)$\\[3pt]
6 & $(20,\allowbreak 202,\allowbreak 838,\allowbreak 1922,\allowbreak 2628,\allowbreak 2155,\allowbreak 1035,\allowbreak 266,\allowbreak 28)$\\[3pt]
7 & $(6,\allowbreak 24,\allowbreak 36,\allowbreak 21,\allowbreak 4)$\\*[3pt]
8 & $(1)$\\[3pt]
\end{longtable}
\endgroup
The coefficients above are positive. For $j>0$, all $f_i(j)$ and
$p_i(j)$ are thus positive. The positive constant term makes
the right side of \eqref{eqn_positive_coefficient_identity} strictly
positive even at $h=0$. Since $(C(1+h))^8>0$, this proves
$\mathcal P(j,d)>0$ throughout the domain.
By \eqref{eqn_positive_stationary_comparison} and
\eqref{eqn_critical_t_derivative}, $H_{\lambda,t}>0$, which is
\eqref{eqn_stationary_implication}.
\end{proof}

\begin{theorem}
\label{thm_global_all_parameters}
For every $\lambda>0$,
\begin{equation}
\label{eqn_global_set}
M(\lambda)=S(\lambda)=F_\lambda(t_\lambda),\qquad
\mathcal U_\lambda=
\left\{\frac{(\sigma_1,\sigma_2,\sigma_3t_\lambda)}
{\sqrt{2+t_\lambda^2}}:\sigma_i\in\{-1,1\}\right\}.
\end{equation}
\end{theorem}

There are eight maximizing unit normals, four projection planes,
and one class under the symmetries of the box.

\begin{proof}
By Proposition~\ref{prop_parameter_continuity},
$R_\lambda$ attains its maximum on $S^2$, and Proposition~\ref{prop_no_rectangles} gives three
nonzero coordinates for every maximizing normal. We make them positive
by sign changes. If the first two were unequal, interchanging them
if necessary would give $0<s<1$ and $t>0$ in the chart. Both partial
derivatives would vanish at this interior maximum, contradicting
Proposition~\ref{prop_no_asymmetric_stationary}. Thus, every maximizing normal satisfies $|u_1|=|u_2|$.
Proposition~\ref{prop_unique_symmetric} gives the unique maximizing
parameter $t_\lambda$. Restoring signs gives the displayed set,
whose eight normals are distinct since $t_\lambda>0$.
\end{proof}

\end{proofaddition}

\paragraph{Averaging comparison for elongated boxes.}
For $\lambda\geq\sqrt2$, averaging the first two coordinates before normalization improves
every asymmetric direction. This gives a second proof in that range.
For a nonzero vector $w=(w_1,w_2,w_3)$ with nonnegative
coordinates, let
\[
N_\lambda(w)=\lambda(w_1+w_2)+w_3,
\qquad
D_\lambda(w)=\sqrt{w_1^2+w_3^2}
+\sqrt{w_2^2+w_3^2}+\lambda\sqrt{w_1^2+w_2^2}.
\]
Both functions are \defn{homogeneous of degree one}, i.e., multiplying $w$ by a
positive factor multiplies their values by the same factor.
Equation~\eqref{eqn_R} therefore becomes
\begin{equation}
\label{eqn_homogeneous_objective}
R_\lambda\left(\frac{w}{\|w\|}\right)
=\frac{\pi\|w\|N_\lambda(w)}{D_\lambda(w)^2}.
\end{equation}
The factor $\|w\|$ is essential when comparing vectors before
normalization.

\begin{theorem}
\label{thm_symmetrization_large}
Let $\lambda\geq\sqrt2$, and let $u=(a,b,c)\in S^2$
with $a>b\geq0$ and $c\geq0$.  Set
\[
v=\left(\frac{a+b}{2},\frac{a+b}{2},c\right).
\]
Then
\[
R_\lambda\left(\frac{v}{\|v\|}\right)>R_\lambda(u).
\]
\end{theorem}

\begin{proof}
Write $m=(a+b)/2$, and consider
\[
w(s)=(m+s,m-s,c),\qquad
0\leq s\leq\frac{a-b}{2}.
\]
Since $N_\lambda(w(s))=2\lambda m+c$ is constant,
it suffices by \eqref{eqn_homogeneous_objective} to show that
\[
f(s)=\frac{D_\lambda(w(s))^2}{\|w(s)\|}
\]
is strictly increasing. At an interior point with $s>0$, let
\[
\alpha=m+s,\quad\beta=m-s,\quad
A_+=\sqrt{\alpha^2+c^2},\quad A_-=\sqrt{\beta^2+c^2},
\quad\rho=\sqrt{\alpha^2+\beta^2},\quad n^2=\rho^2+c^2.
\]
Thus $D:=D_\lambda(w(s))=A_++A_-+\lambda\rho$.
For $h(x)=x/\sqrt{x^2+c^2}$, differentiation gives
\[
D'=h(\alpha)-h(\beta)+\frac{2\lambda s}{\rho},\qquad
\frac{d}{ds}\log f(s)=\frac{2s}{D}\,G,
\]
where
\begin{equation}
\label{eqn_averaging_derivative}
G=\frac{2(h(\alpha)-h(\beta))}{\alpha-\beta}
-\frac{A_++A_-}{n^2}
+\lambda\frac{\rho^2+2c^2}{\rho n^2}.
\end{equation}
The first term is nonnegative, since
$h'(x)=c^2/(x^2+c^2)^{3/2}\geq0$.
The Cauchy--Schwarz inequality gives
\[
A_++A_-\leq\sqrt2\sqrt{\rho^2+2c^2}.
\]
Using $\lambda\geq\sqrt2$ and
$\sqrt{\rho^2+2c^2}\geq\rho$, we obtain
\[
\lambda\frac{\rho^2+2c^2}{\rho}
\geq\lambda\sqrt{\rho^2+2c^2}
\geq\sqrt2\sqrt{\rho^2+2c^2}
\geq A_++A_-.
\]
Thus the last two terms of \eqref{eqn_averaging_derivative}
have nonnegative sum.  If $c>0$, strict monotonicity of $h$
makes the first term positive.  If $c=0$, the inequality
$\alpha+\beta<\sqrt2\sqrt{\alpha^2+\beta^2}$ is strict for
$s>0$, so the last two terms have positive sum.  Thus, 
$f'(s)>0$ throughout the open interval.  Continuity gives the
strict comparison at the endpoint, including the case $b=c=0$.
\end{proof}

At $t=0$, the $s$ derivatives of the extension above give
\[
H_{\lambda,ss}(0,0)
=F_\lambda(0)\frac{2-\lambda\sqrt2}{2+\lambda\sqrt2}.
\]
For $0<\lambda<\sqrt2$, this is positive while
$H_{\lambda,s}(0,0)=0$, so small nonzero $s$ satisfy
$H_\lambda(s,0)>H_\lambda(0,0)$. Averaging the first two
coordinates of $v(s,0)$ and then normalizing gives $v(0,0)$.
Thus, $\sqrt{2}$ is the smallest possible threshold for this averaging procedure.
These rectangular directions are not global maximizers.

\subsection{Improving roundness by averaging the first two coordinates}
\label{subsect_arithmetic_mean_comparison}

We replace the first two coordinates by their arithmetic mean and
increase the third to preserve unit length. In
Theorem~\ref{thm_symmetrization_large}, the third coordinate stays fixed
before normalization, and $\lambda\geq\sqrt2$ is required.

\begin{theorem}
\label{thm_stronger_averaging}
For a nonnegative unit normal $u=(x,y,z)$, let 
\[
m=\frac{x+y}{2},\qquad w=\sqrt{1-2m^2},\qquad
\bar u=(m,m,w).
\]
Then, for every $\lambda>0$,
\[
R_\lambda(u)\leq R_\lambda(\bar u),
\]
with equality if and only if $x=y$.
\end{theorem}

For the area and perimeter comparison, write
\[
c_1=\sqrt{x^2+y^2},\quad c_0=\sqrt2m,\quad
K_1=\sqrt{1-x^2}+\sqrt{1-y^2},\quad K_0=2\sqrt{1-m^2}.
\]
Since $w^2-z^2=(x-y)^2/2$, the area increases when $x\ne y$.
The perimeter has two competing changes: $K_0\geq K_1$ by concavity
of $\sqrt{1-x^2}$, whereas $c_0\leq c_1$. Clearing positive
denominators puts their combined effect into a cubic polynomial: 
$R_\lambda(u)\leq R_\lambda(\bar u) \Longleftrightarrow P(\lambda)\geq 0$, 
where 
\begin{align}
P(\lambda) &= (2\lambda m+w)(K_1+\lambda c_1)^2
 -(2\lambda m+z)(K_0+\lambda c_0)^2
= a_0+a_1\lambda+a_2\lambda^2+a_3\lambda^3,
\label{eqn_averaging_polynomial}
\end{align}
where 
\begin{align*}
a_0&=wK_1^2-zK_0^2,\\
a_1&=2m(K_1^2-K_0^2)+2(wK_1c_1-zK_0c_0),\displaybreak[0]\\
a_2&=4m(K_1c_1-K_0c_0)+wc_1^2-zc_0^2,\\
a_3&=m(x-y)^2.
\end{align*}
For $a_0,a_2\geq0$, completing the square gives
\begin{equation}
\label{eqn_completed_square}
P(\lambda)=(\sqrt{a_0}-\lambda\sqrt{a_2})^2
+\lambda(a_1+2\sqrt{a_0a_2})+a_3\lambda^3.
\end{equation}
For $x\ne y$, $m>0$ and $a_3>0$, so strict improvement follows once
\begin{equation}
\label{eqn_averaging_criterion}
a_0\geq0,\qquad a_2\geq0,\qquad
a_1+2\sqrt{a_0a_2}\geq0.
\end{equation}
At $u=e_1$, we have $a_1=\sqrt2-2<0$, so a coefficient
can be negative. The next three lemmas give bounds that will be combined to prove
\eqref{eqn_averaging_criterion}.

Write $p=xy$ and introduce
\[
h=\sqrt{z^2+p^2}-p,\qquad
a=\frac{(x-y)^2}{1+h}=1-h-2p.
\]
The identity $h^2+2ph=z^2$ removes the radical, while $a$ measures
asymmetry. We have $h\geq0$, $a\geq0$, and $h+a\leq1$.
For the estimates below, assume $a>0$, so $h<1$, and let 
$A=2m$, $X=K_1$, $Y=K_0$. Direct substitution gives
\begin{align*}
z^2&=h(1-a),&w^2&=h+\frac{a(1-h)}2,\\
X^2&=(1+h)(2-a),&Y^2&=X^2+2a,\\
A^2&=(1-h)(2-a),&
c_1^2&=1-h+ah,\qquad \qquad c_0=A/\sqrt2.
\end{align*}

The coefficient $a_2$ can also be written as
\begin{equation}
\label{eqn_a2_useful_form}
a_2=2A(Xc_1-Yc_0)+(w-z)(1+wz),\qquad
w-z=\frac{a(1+h)}{2(w+z)}.
\end{equation}
These identities follow from $c_1^2=1-z^2$ and $c_0^2=1-w^2$.

\begin{lemma}
\label{lemma_mixed_linear_bound}
With these parameters,
$a_1\geq(\sqrt{2} - 2) a A$.
Moreover, $a_1>0$ when $h\geq1/2$ and $a>0$.
\end{lemma}
\begin{proof}
Define
\[
L=\frac{Xc_1}{A},\qquad B=\frac{Y}{\sqrt2}=\sqrt{1+w^2}.
\]
Then
\[
a_1=2A(wL-zB-a),\qquad
L^2=\frac{(1+h)(1-h+ah)}{1-h}.
\]
The domain constraint $a\leq1-h$ makes the following expression
nonnegative:
\[
\begin{aligned}
N &= w^2L^2-z^2B^2-\frac{a^2}{2} 
= \frac{a\bigl((1-h-a)(3h^2+1)+2ah(2-h+h^2)\bigr)}
{2(1-h)^2}\geq0.
\end{aligned}
\]
The square identity
\[
N^2-2a^2z^2B^2
=\frac{a^2\bigl(1-4h-h^2-a(1-h)\bigr)^2}{4(1-h)^2}
\geq0
\]
therefore implies $N\geq\sqrt2azB$. Thus,
\[
w^2L^2\geq\left(zB+\frac a{\sqrt2}\right)^2,
\qquad wL-zB\geq\frac a{\sqrt2}.
\]
We substitute into the formula for $a_1$ to obtain the first claim.

For $h\geq1/2$, replace $N$ by
\[
N_1=w^2L^2-z^2B^2-a^2
=a\left(\frac{3h^2+1}{2(1-h)}-a(1-h)\right)>0.
\]
The fraction in parentheses before subtraction is at least
$7/4$, while $a(1-h)\leq(1-h)^2\leq1/4$. Expansion gives
\[
\frac{N_1^2-4a^2z^2B^2}{a^2}
=\frac{q(h)}{4(1-h)^2}
+a(3h-1)(h+1)+a^2(1-h^2),
\]
where, for $1/2\leq h<1$,
\[
q(h)=\frac{1+(2h-1)\bigl(56h^2(1-h)+44h^2+226h-15\bigr)}{16}>0.
\]
Here, $226h - 15 \geq 98$.
Thus $N_1>2azB$, which gives $wL>zB+a$ and $a_1>0$.
\end{proof}

\begin{lemma}
\label{lemma_a0_quantitative}
For $a>0$, we have $a_0>0$. If $0\leq h\leq1/2$, then
\[
a_0\geq\frac{a(1-h)^2}{\sqrt2}.
\]
\end{lemma}
\begin{proof}
Let $r=1-h$, $C=r^2/\sqrt2$, and
\[
D=w^2X^4-z^2Y^4-a^2C^2,\qquad
E=D^2-4a^2C^2z^2Y^4.
\]
The identity
\[
\begin{aligned}
\frac{rD}{a}
&=2r(1+h)(r-a)^2
+ \frac{3+5h+hr(h^2+h+3)}2\,a(r-a) 
+ h(4+r^3)a^2\geq0
\end{aligned}
\]
holds throughout $0\leq h<1$, $0<a\leq r$. Hence $D\geq0$, and
\[
w^2X^4-z^2Y^4=D+a^2C^2>0
\]
proves $a_0=wX^2-zY^2>0$ on the domain.

For $h\leq1/2$, the desired bound follows if $E\geq0$. That is, 
together with $D\geq0$, this gives
\[
D\geq2aCzY^2,\qquad
w^2X^4\geq(zY^2+aC)^2,
\]
and taking nonnegative square roots provides $a_0\geq aC$.
To prove $E\geq0$, for $0\leq h<1/2$ and $0\leq a<1-h$, we write
\[
h=\frac{H}{2(1+H)},\qquad
a=\frac{(1-h)V}{1+V},\qquad \mbox{where } H,V\geq 0.
\]
After substitution, define
\[
\mathcal E(H,V)
=(2(1+H))^{10}(1+V)^4\frac{E}{a^2}.
\]
The quotient $E/a^2$ is a polynomial, so it is defined also at $a=0$.
Expansion gives
\begin{equation}
\label{eqn_a0_positive_polynomial}
\mathcal E(H,V)
=(48V-16HV^2)^2+H^2(92V-32V^2)^2
+\sum_{i=0}^{10}b_iH^i\sum_{j=0}^4c_{ij}V^j,
\end{equation}
where the coefficients are
\begingroup
\setlength{\arraycolsep}{3pt}
\[
\begin{array}[t]{@{}c|c|rrrrr@{}}
i&b_i&c_{i0}&c_{i1}&c_{i2}&c_{i3}&c_{i4}\\
\hline
0&\rule{0pt}{2.5ex}2^{11}&2&3&0&0&0\\
1&2^{8}&128&184&61&0&0\\
2&2^{4}&7104&9920&2595&0&32\\
3&2^{8}&876&1210&409&8&52\\
4&2^{5}&8664&12160&5217&1672&1352\\
5&2^{5}&6960&10364&6579&4338&2496
\end{array}
\qquad\quad
\begin{array}[t]{@{}c|c|rrrrr@{}}
i&b_i&c_{i0}&c_{i1}&c_{i2}&c_{i3}&c_{i4}\\
\hline
6&\rule{0pt}{2.5ex}2^{3}&14536&24664&25001&22908&11396\\
7&2^{4}&2380&5166&8277&8892&4100\\
8&1&7104&23784&56181&65488&28944\\
9&1&576&4272&13541&16530&7136\\
10&2^{-2}&0&1440&5601&7044&3004
\end{array}
\]
\endgroup
Every term in \eqref{eqn_a0_positive_polynomial} is nonnegative, so
$E\geq0$. Continuity includes $h=1/2$ and $a=1-h$, thus completing the bound.
\end{proof}

\begin{lemma}
\label{lemma_a2_small_h}
If $0\leq h\leq\sqrt5-2$ and $0<a\leq1-h$, then
\[
\frac{a_2}{a}\geq\frac{2-a}{8(1-h)}.
\]
\end{lemma}
\begin{proof}
We retain the definitions $L=Xc_1/A$ and $B=\sqrt{1+w^2}$, and let 
$Q=1-4h-h^2\geq0$. Rationalizing $L-B$ gives
\begin{equation}
\label{eqn_a2_rationalized}
\frac{a_2}{a}
=-\frac{(2-a)Q}{L+B}
+\frac{(1+h)(1+wz)}{2(w+z)}.
\end{equation}
We first bound the denominator in the negative term. The identities
\[
L^2=1+h+\frac{ah(1+h)}{1-h},\qquad
B^2=1+h+\frac{a(1-h)}2
\]
give $L,B\geq\sqrt{1+h}$. Since $h\leq\sqrt5-2<1/4$ and
$a\leq1-h$, both $B$ and $\sqrt{1+h}$ are less than $5/4$.
Thus, 
\[
B-\sqrt{1+h}
=\frac{a(1-h)}{2(B+\sqrt{1+h})}
\geq\frac{a(1-h)}5.
\]
Also, $2\sqrt{1+h}\geq2+9h/10$ on $0\leq h\leq1/4$,
as follows by squaring $1+9h/20$. Hence, 
\begin{equation}
\label{eqn_denominator_lower}
L+B\geq2+\frac9{10}h+\frac{a(1-h)}5.
\end{equation}

Define the following polynomials:
\begin{alignat*}{2}
B_0&=20+9h+2a(1-h),
&\qquad \Pi&=w^2z^2
   = h(1-a)\left(h+\frac{a(1-h)}2\right),\\
N &=(2-a)\bigl(80(1-h)(1-4h-h^2) +B_0\bigr),
& J&=D^2(1+\Pi)-N^2\Sigma,\\
D &=4(1-h)(1+h)B_0,
& W&=J^2-4\Pi(N^2-D^2)^2.\\
\Sigma&=w^2+z^2=2h+\frac{a(1-3h)}2,
&&
\end{alignat*}
It suffices to prove the inequality
\begin{equation}
\label{eqn_radical_comparison}
\frac{1+wz}{w+z}\geq\frac ND.
\end{equation}
The right hand side equals
\[
\frac{2(2-a)}{1+h}
\left(\frac{1-4h-h^2}{2+9h/10+a(1-h)/5}
+\frac1{8(1-h)}\right).
\]
Substitution of \eqref{eqn_radical_comparison} and
\eqref{eqn_denominator_lower} into \eqref{eqn_a2_rationalized}
cancels the terms containing $Q$ in the resulting lower bound,
giving $a_2/a\geq(2-a)/(8(1-h))$.

We prove \eqref{eqn_radical_comparison} on the larger region
$0\leq h\leq1/4$, $0\leq a\leq1-h$, except at $h=a=0$.
For $h<1/4$ and $a<1-h$, substitute
\[
h=\frac{H}{4(1+H)},\qquad
a=\frac{(4+3H)V}{4(1+H)(1+V)},\qquad 
\mbox{where } H,V \geq 0.
\]
For a polynomial $F(h,a)=\sum f_{ij}h^ia^j$ of degree at most
$m$ in $a$ and total degree at most $n$, define
\begin{equation}
\label{eqn_polynomial_transform}
\mathfrak T_{m,n}F
=\sum_{j=0}^{m}\sum_{i=0}^{n-j}
f_{ij}H^i(4+3H)^jV^j
(4(1+H))^{n-i-j}(1+V)^{m-j}.
\end{equation}
This is $F$ after substitution multiplied by the positive factor
$(4(1+H))^n(1+V)^m$. Let
\[
\widehat J=\mathfrak T_{5,12}J,\qquad
\widehat W=\mathfrak T_{10,24}W.
\]
For $\widehat W$, subtract the nonnegative expression
\begin{equation}
\label{eqn_positive_square_product}
\mathscr S(H,V)
=2^{42}HV
\bigl(15411326768+176848957827H+15175337628V\bigr)
(1-16HV^2)^2.
\end{equation}
Write $\mathscr R=\widehat W-\mathscr S$. We will show that
$\widehat J$ and $\mathscr R$ have nonnegative coefficients.

We expand the binomials in \eqref{eqn_polynomial_transform} 
to obtain the following coefficient of $H^rV^s$: 
\begin{equation}
\label{eqn_coefficient_rule}
\sum_{j=0}^{m}\sum_{i=0}^{n-j}
f_{ij}\binom{m-j}{s-j}
\sum_{\ell=0}^{j}
\binom{j}{\ell}3^\ell 4^{n-i-\ell}
\binom{n-i-j}{r-i-\ell}.
\end{equation}
Take a binomial coefficient to be zero when its lower index is
outside its usual range. Applying this formula to $J,W$ and subtracting
\eqref{eqn_positive_square_product} for the latter gives the bounds
below. Here $\mathsf{coeff}_{F}(H^rV^s)$ is the number multiplying
$H^rV^s$ in the polynomial $F(H,V)$:
\[
\min_{0\leq s\leq5}\mathsf{coeff}_{\widehat J}(H^rV^s)\geq b_r,\qquad
\min_{0\leq s\leq10}\mathsf{coeff}_{\mathscr R}(H^rV^s)\geq c_r.
\]
\[
\begin{array}[t]{c|cc|c|c}
r&b_r&c_r&r&c_r\\ \hline
0&\rule{0pt}{2.5ex} 10^{10}&10^{21}&13&10^{28}\\
1&10^{11}&10^{22}&14&10^{28}\\
2&10^{12}&0&15&10^{27}\\
3&10^{13}&0&16&10^{27}\\
4&10^{13}&10^{25}&17&10^{27}\\
5&10^{13}&10^{26}&18&10^{27}\\
6&10^{13}&10^{26}&19&10^{26}\\
\end{array}
\qquad
\qquad
\qquad
\begin{array}[t]{c|cc|c|c}
r&b_r&c_r&r&c_r\\ \hline
7&\rule{0pt}{2.5ex} 10^{13}&10^{26}&20&10^{25}\\
8&10^{13}&10^{27}&21&10^{25}\\
9&10^{13}&10^{27}&22&10^{24}\\
10&10^{12}&10^{27}&23&10^{23}\\
11&10^{12}&10^{27}&24&10^{22}\\
12&10^{11}&10^{28}&&\\
\end{array}
\]
The lower bounds in the table show that $\widehat J$ and
$\mathscr R$ have nonnegative coefficients. Their constant
coefficients are positive since  $b_0 > 0$ and $c_0>0$.
Hence, $\widehat J,\mathscr R>0$ for $H,V\geq0$.
Since $\widehat W=\mathscr R+\mathscr S$ and $\mathscr S\geq0$,
the positive factors in \eqref{eqn_polynomial_transform}
give $J,W>0$ in the interior. Continuity gives $J,W\geq0$
on the boundary.

Since $J\geq0$ and $W\geq0$, we have
\[
J\geq2\sqrt\Pi\,|N^2-D^2|
\geq2\sqrt\Pi\,(N^2-D^2).
\]
Rearranging gives
\[
D^2(1+\sqrt\Pi)^2\geq N^2(\Sigma+2\sqrt\Pi).
\]
Here $D>0$ and $N>0$. For the latter sign, on the larger region, 
we have $1-4h-h^2\geq-1/16$ and $B_0\geq20$, so the bracket
in the definition of $N$ is at least $15$. Also $\sqrt\Pi=wz$, and
$\Sigma+2\sqrt\Pi=(w+z)^2$. Taking nonnegative square roots
proves \eqref{eqn_radical_comparison}. Under the lemma's hypotheses, $a>0$ gives
$w^2=h+a(1-h)/2>0$. Since $z\geq0$, the denominator
$w+z$ is positive.
\end{proof}

\begin{proof}[Proof of Theorem~\ref{thm_stronger_averaging}]
If $x=y$, then $u=\bar u$ and equality holds. Suppose $x\ne y$,
so $a>0$, $A>0$, and $0\leq h<1$. Lemma~\ref{lemma_a0_quantitative}
gives $a_0>0$ throughout this domain.

For $h\geq\sqrt5-2$, the identity
\[
(Xc_1)^2-(Yc_0)^2
=\frac{a(2-a)(h^2+4h-1)}2
\]
shows that $Xc_1-Yc_0\geq0$. Also
$2 hw^2 + (1-h)z^2 = h(1+h)$,
so the weighted Cauchy--Schwarz inequality gives
\[
(w+z)^2
\leq\bigl(2hw^2+(1-h)z^2\bigr)
\left(\frac1{2h}+\frac1{1-h}\right)
=\frac{(1+h)^2}{2(1-h)}.
\]
Equation~\eqref{eqn_a2_useful_form} therefore implies
\[
\frac{a_2}{a}\geq
\frac{(1+h)(1+wz)}{2(w+z)}
\geq\sqrt{\frac{1-h}{2}}>0.
\]
Together with Lemma~\ref{lemma_a2_small_h}, this gives $a_2>0$ throughout.

For $\sqrt5-2\leq h\leq1/2$, the preceding bound and
Lemma~\ref{lemma_a0_quantitative} give
\[
\frac{a_0a_2}{a^2A^2}
\geq\frac{(1-h)^{3/2}}{2(2-a)}
\geq\frac1{8\sqrt2}.
\]
For $0\leq h\leq\sqrt5-2$, the two quantitative lemmas give
the same product bound directly:
\[
a_0a_2\geq\frac{a^2(1-h)(2-a)}{8\sqrt2}
=\frac{a^2A^2}{8\sqrt2}.
\]
Using Lemma~\ref{lemma_mixed_linear_bound}, we conclude that
\[
a_1+2\sqrt{a_0a_2}
\geq aA\left(\sqrt2-2+2^{-3/4}\right)>0,
\qquad \mbox{for } 0\leq h\leq1/2.
\]
The constant is positive since $2^{-3/4}>2-\sqrt2$, which reduces
by squaring positive quantities to $289>288$. For $h\geq1/2$, the mixed
inequality follows instead from $a_1>0$.
The three inequalities in \eqref{eqn_averaging_criterion} now hold, so
\eqref{eqn_completed_square} gives
$P(\lambda)\geq a_3\lambda^3>0$ for every $\lambda>0$,
proving the strict comparison.
\end{proof}

\section{Limiting behavior, geometry of the shadow, and perturbations of maximizing directions}
\label{section_limits_geometry_perturbation}

\subsection{Flat and elongated limits}
\label{subsec_extreme_limits}

The upper bounds below follow from estimates valid for every
projection direction.

\subsubsection{Flat boxes}
\begin{proposition}\label{prop_flat_bound}
For every $\lambda>0$,
\begin{equation}
\label{eqn_flat_sandwich}
\frac\pi4<M(\lambda)\leq\frac\pi4+\pi\sqrt2\lambda.
\end{equation}
It follows that 
\begin{equation}
\label{eqn_flat_limit}
\lim_{\lambda\to0^+}M(\lambda)=\frac\pi4.
\end{equation}
\end{proposition}
\begin{proof}
Changing coordinate signs leaves $R_\lambda(u)$ unchanged,
so we may assume $u=(x,y,z)$ with $x,y,z \geq 0$. 
Let 
\[
r=\sqrt{x^2+y^2},\qquad
T=\sqrt{1-x^2}+\sqrt{1-y^2}.
\]
The constraint $x^2+y^2+z^2=1$ gives
\[
T^2=1+z^2+2\sqrt{z^2+x^2y^2}\geq(1+z)^2\geq1.
\]
Since $x+y\leq\sqrt2r\leq\sqrt2$, formula~\eqref{eqn_R} implies
\begin{align*}
\frac{R_\lambda(u)}\pi
&= \frac{z+\lambda(x+y)}{(T+\lambda r)^2}
\leq\frac{z+\lambda(x+y)}{T^2} 
\leq\frac{z}{(1+z)^2}+\sqrt2\lambda
\leq\frac14+\sqrt2\lambda.
\end{align*}
The last step uses $(1-z)^2\geq0$. 
Taking the maximum over $u$ gives the upper bound.
Proposition~\ref{prop_no_rectangles} gives the strict lower bound,
and the squeeze theorem gives the limit.
\end{proof}

By Theorem~\ref{thm_global_all_parameters} and \eqref{eqn_flat_t},
the nonnegative maximizing direction satisfies
\[
\widehat u_\lambda=u(t_\lambda)
=\frac{(t_\lambda^{-1},t_\lambda^{-1},1)}
{\sqrt{1+2t_\lambda^{-2}}}
\longrightarrow e_3,\qquad \lambda\to0^+.
\]

\subsubsection{Elongated boxes}
Define
\[
q=\sqrt2-1,\qquad k_*=2-\sqrt2,\qquad
m_\infty=\frac{\pi}{4\sqrt2-2}
=\frac{\pi(1+2\sqrt2)}{14}.
\]
To examine horizontal components of order $1/\lambda$, fix $k\geq0$
and, for $\lambda>k$, take
$x=y=k/(\sqrt2\lambda)$ and $z=\sqrt{1-k^2/\lambda^2}$.
As $\lambda\to\infty$, formula~\eqref{eqn_R} tends to $\pi f(k)$, where
\[
f(k)=\frac{1+\sqrt2k}{(2+k)^2}.
\]
The square identity below shows that $f$ has its unique maximum at
$k=k_*$, suggesting the test directions in the next theorem.

\begin{theorem}
\label{theorem_long_bound}
For $\lambda>k_*$, let
\[
w_\lambda=
\left(\frac q\lambda,\frac q\lambda,
\sqrt{1-\frac{2q^2}{\lambda^2}}\right).
\]
Then
\begin{equation}
\label{eqn_long_sandwich}
\frac{\pi\bigl(2q+\sqrt{1-2q^2/\lambda^2}\bigr)}
{\bigl(2\sqrt{1-q^2/\lambda^2}+\sqrt2q\bigr)^2}
\leq M(\lambda)
\leq m_\infty\left(\frac{\lambda+2}{\lambda+1}\right)^2.
\end{equation}
The upper bound is valid for every $\lambda>0$, and
\begin{equation}
\label{eqn_long_limit}
\lim_{\lambda\to\infty}M(\lambda)=m_\infty.
\end{equation}
\end{theorem}
\begin{proof}
The unit vector $w_\lambda$ gives the left side of
\eqref{eqn_long_sandwich} by \eqref{eqn_R}. The limit of this lower bound is 
\[
\frac{\pi(1+2q)}{(2+\sqrt2q)^2}=m_\infty.
\]
For the upper bound, take any nonnegative unit direction $u=(x,y,z)$,
and retain $r=\sqrt{x^2+y^2}$ and
$T=\sqrt{1-x^2}+\sqrt{1-y^2}$. Set $k=\lambda r$.
Since $\sqrt{1-x^2}\geq1-x^2$ and similarly for $y$,
$T\geq2-r^2$. Also $0\leq r\leq1$ gives
\[
(\lambda+2)r^2\leq\lambda r+2,
\qquad
T+k\geq2+k-r^2
\geq\frac{\lambda+1}{\lambda+2}(2+k).
\]
Using $z \leq 1$ and $x+y\leq\sqrt2r$ results in 
\begin{equation}
\label{eqn_direction_upper}
\frac{R_\lambda(u)}\pi
\leq\left(\frac{\lambda+2}{\lambda+1}\right)^2
\frac{1+\sqrt2k}{(2+k)^2}
\leq\left(\frac{\lambda+2}{\lambda+1}\right)^2
\frac{m_\infty}\pi.
\end{equation}
The last step follows from
\[
(2+k)^2-(4\sqrt2-2)(1+\sqrt2k)=(k-k_*)^2\geq0.
\]
Taking the maximum over directions gives the upper bound. Both sides
of \eqref{eqn_long_sandwich} tend to $m_\infty$, thus proving the limit.
\end{proof}

\begin{corollary}
\label{cor_maximizing_directions}
For any choice of maximizing directions
$\widehat u_\lambda=(x_\lambda,y_\lambda,z_\lambda)$ with nonnegative coordinates,
\begin{equation}
\label{eqn_long_directions}
\lambda x_\lambda\longrightarrow\sqrt2-1,\qquad
\lambda y_\lambda\longrightarrow\sqrt2-1,\qquad
z_\lambda\longrightarrow1,
\qquad \lambda\to\infty.
\end{equation}
\end{corollary}
\begin{proof}
Theorem~\ref{thm_global_all_parameters} gives
$\widehat u_\lambda=u(t_\lambda)$, and \eqref{eqn_long_t} gives
\[
\lambda x_\lambda=\lambda y_\lambda
=\frac{\lambda}{\sqrt{2+t_\lambda^2}}
\longrightarrow\frac1{1+\sqrt2}=\sqrt2-1,
\qquad
z_\lambda=\frac{t_\lambda}{\sqrt{2+t_\lambda^2}}
\longrightarrow 1.
\]
This concludes the proof.
\end{proof}

Although $w_\lambda\to e_3$, its horizontal components have order
$1/\lambda$, so their products with the elongated side length remain
nonzero. In particular,
\[
\lim_{\lambda\to\infty}R_\lambda(w_\lambda)
=m_\infty>\frac\pi4
=\lim_{\lambda\to\infty}R_\lambda(e_3).
\]
Thus, fixing the direction before taking the limit can miss the
limiting maximum.

\subsection{Transitions of the geometry of the shadow}
\label{subsection_transitions}

The fixed cube diagonal illustrates why the maximizing tilt must
change with $\lambda$.

\begin{proposition}
\label{prop_fixed_diagonal}
For $w=(1,1,1)/\sqrt3$,
\begin{equation}
\label{eqn_fixed_diagonal_value}
R_\lambda(w)=\frac{\pi\sqrt3(2\lambda+1)}{2(\lambda+2)^2},
\qquad
R_\lambda(w)>\frac\pi4
\quad\Longleftrightarrow\quad
3\sqrt3-5<\lambda<1+\sqrt3.
\end{equation}
Nevertheless, $w$ is a local maximizer only for $\lambda=1$.
\end{proposition}

\begin{proof}
Substitute $t=1$ into $F_\lambda(t)$.  The comparison with
$\pi/4$ reduces to
\[
\lambda^2+(4-4\sqrt3)\lambda+4-2\sqrt3<0.
\]
The quadratic on the left has roots  
$3\sqrt3-5$ and $1+\sqrt3$, proving
\eqref{eqn_fixed_diagonal_value}. By
Proposition~\ref{prop_unique_symmetric}, $t_\lambda = 1$ precisely when
$\lambda=1$, and $F_\lambda'(1)>0$ otherwise. 
At $\lambda=1$, Theorem~\ref{thm_cube_theorem} shows that
$u(1)=(1,1,1)/\sqrt3$ attains the maximum roundness
$M(1)=\pi/(2\sqrt3)$ over all projection directions.
\end{proof}

Thus a shadow with roundness greater than $\pi/4$ does not
necessarily attain the maximum roundness $M(\lambda)$.

\begin{example}
For $\lambda=2$, the directions $u(1)$ and $u(3)$ give
\begin{align*}
A_2(u(3))=\frac{28}{\sqrt{11}}
&<\frac{20}{\sqrt3}=A_2(u(1)),\\
R_2(u(3))=\frac{7\sqrt{11}\pi}{48+16\sqrt5}
&>\frac{5\sqrt3\pi}{32}=R_2(u(1)).
\end{align*}
Here, $R_2(u(3)) \approx 0.8706$ and $R_2(u(1)) \approx 0.8502$.
Thus, a larger shadow area does not guarantee greater roundness.
\end{example}

\paragraph{Geometry of the shadow in a maximizing direction.}
Although $u(t_\lambda)$ varies smoothly by
\eqref{eqn_parameter_derivative}, the symmetry of its shadow can change.
Let $t=t_\lambda$,
$r=\sqrt{2+t^2}$, and $a=\sqrt{1+t^2}$.  The vectors
\[
b_1=\frac{(1,-1,0)}{\sqrt2},\qquad
b_2=\frac{(t,t,-2)}{\sqrt2\,r}
\]
form an orthonormal basis of the projection plane.  In this basis,
the generators of the shadow are
\begin{equation}
\label{eqn_optimal_shadow_geometry}
p_1=\left(\frac1{\sqrt2},\frac{t}{\sqrt2\,r}\right),\qquad
p_2=\left(-\frac1{\sqrt2},\frac{t}{\sqrt2\,r}\right),\qquad
p_3=\left(0,-\frac{\sqrt2\lambda}{r}\right).
\end{equation}
The shadow is $\sum_{i=1}^3[-p_i,p_i]$.  Its three pairs of
opposite edges have lengths
\[
\frac{2a}{r},\qquad \frac{2a}{r},\qquad
\frac{2\sqrt2\lambda}{r}.
\]
If $\gamma=\arctan(t/r)$, the three edge directions have
angles $\gamma$, $\pi/2$, and $\pi-\gamma$ modulo
$\pi$.  The interior angles are therefore
$\pi/2+\gamma$ at four vertices and $\pi-2\gamma$ at
the other two.

At $\lambda=1$, we have $t=1$ and $\gamma=\pi/6$,
so all edges and angles agree and the shadow is regular.  For
$\lambda\ne1$, Proposition~\ref{prop_unique_symmetric} gives
$t>1$, hence
$\pi/6<\gamma<\pi/4$.  Four interior angles lie strictly
between $2\pi/3$ and $3\pi/4$, and two lie strictly
between $\pi/2$ and $2\pi/3$.  Every symmetry preserves
the pair of vertices with angles $\pi-2\gamma$, and therefore
the line through them. It also fixes the centroid, the origin, so it
is an orthogonal map. Such a map acts by an independent sign on that
line and its perpendicular, giving at most four possibilities.
The reflections in the two coordinate axes in
\eqref{eqn_optimal_shadow_geometry}, their composition, and the identity give all four. Thus, this shadow has two reflection axes when
$\lambda\ne1$, whereas the regular cube shadow has six.

Every normal in \eqref{eqn_global_set} is obtained from $u(t_\lambda)$
by coordinate sign changes. By \eqref{eqn_projection_equivariance},
these carry one shadow isometrically to the other, so the computed
edge lengths, angles, and reflection counts hold at all eight maximizers.

\subsection{Perturbations of maximizing directions}
\label{subsection_deformed_stability}

\begin{theorem}
\label{thm_general_stability}
Fix $\lambda>0$, let $t_*=t_\lambda$ and
$n=\sqrt{2+t_*^2}$, and define
\begin{equation}
\label{eqn_stability_coefficients}
\alpha=-\frac12H_{\lambda,ss}(0,t_*),\qquad
\beta=-\frac12F_\lambda''(t_*),\qquad
a=\min\{\alpha,\beta\},\qquad b=\max\{\alpha,\beta\}.
\end{equation}

These numbers are positive. There exists $\varepsilon_\lambda>0$
such that, with $d_\lambda(u)=\dist(u,\mathcal U_\lambda)$,
every $u\in S^2$ with $d_\lambda(u)<\varepsilon_\lambda$ satisfies
\begin{equation}
\label{eqn_global_height_local_stability}
\frac{an^2}{4}\,d_\lambda(u)^2
\leq M(\lambda)-R_\lambda(u)
\leq bn^4\,d_\lambda(u)^2.
\end{equation}

\end{theorem}

\begin{proof}

Use the chart $v(s,t)$ and objective $H_\lambda(s,t)$ from
\eqref{eqn_chart} and \eqref{eqn_full_objective}. By
\eqref{eqn_global_set}, $H_\lambda(0,t_*)=M(\lambda)$.
Proposition~\ref{prop_local_maximum_all_lambda} and
\eqref{eqn_full_hessian} give zero gradient and coordinate Hessian
$\diag(-2\alpha,-2\beta)$, with $\alpha,\beta>0$.

Write $\tau=t-t_*$, $\rho^2=s^2+\tau^2$, and
\[
P(s,\tau)=\alpha s^2+\beta\tau^2.
\]
On a small closed coordinate disk inside $|s|<1$, $t>0$, the third
derivatives of $H_\lambda$ are bounded. Taylor's theorem gives
\begin{equation}
\label{eqn_loss_taylor}
M(\lambda)-H_\lambda(s,t_*+\tau)
=P(s,\tau)+E_H(s,\tau),\qquad
|E_H(s,\tau)|\leq C_H\rho^3
\end{equation}
with a uniform remainder bound. Also,
\[
a\rho^2\leq P(s,\tau)\leq b\rho^2.
\]

By \eqref{eqn_chart_tangents}, the coordinate tangent vectors are
orthogonal with squared lengths $2/n^2$ and $2/n^4$. 
We thus square the chart's Taylor expansion to obtain 
\begin{equation}
\label{eqn_distance_taylor}
\|v(s,t_*+\tau)-u_\lambda\|^2
=Q(s,\tau)+E_d(s,\tau),\qquad
Q(s,\tau)=\frac2{n^2}s^2+\frac2{n^4}\tau^2,
\end{equation}
where $|E_d(s,\tau)|\leq C_d\rho^3$ uniformly on a smaller
closed disk. The vector remainder is $O(\rho^2)$, its
cross term with the linear part is $O(\rho^3)$, and its square
is $O(\rho^4)$.  Since $n>1$,
\[
\frac2{n^4}\rho^2\leq Q(s,\tau)\leq\frac2{n^2}\rho^2.
\]
We shrink the disk so that
$C_H\rho\leq a/3$ and $C_d\rho\leq2/(3n^4)$.
The errors in \eqref{eqn_loss_taylor} and
\eqref{eqn_distance_taylor} are then at most one third of their
respective quadratic terms. Thus
\begin{align*}
\frac23a\rho^2
&\leq M(\lambda)-H_\lambda(s,t_*+\tau)
\leq\frac43b\rho^2,\\
\frac4{3n^4}\rho^2
&\leq\|v(s,t_*+\tau)-u_\lambda\|^2
\leq\frac8{3n^2}\rho^2.
\end{align*}
Eliminating $\rho^2$ gives the bounds with $\|u-u_\lambda\|^2$ in
place of $d_\lambda(u)^2$. The continuous inverse
\eqref{eqn_chart_inverse} shows that they hold in a Euclidean
neighborhood of $u_\lambda$.

By \eqref{eqn_global_set} and $t_*\geq1$, distinct maximizers are
separated by at least $2/n$. Shrink $\varepsilon_\lambda$ so that
$\varepsilon_\lambda\leq1/n$. If
$\|u-u_\lambda\|<\varepsilon_\lambda$, every other maximizer $w$
satisfies
\[
\|u-w\|\geq\frac2n-\|u-u_\lambda\|>\|u-u_\lambda\|.
\]
Thus $u_\lambda$ is the unique nearest maximizer and
$d_\lambda(u)=\|u-u_\lambda\|$ there. Coordinate sign changes
preserve the quotient and distance, so the same estimates hold
near every element of $\mathcal U_\lambda$.
\end{proof}

The expressions for the coefficients in
\eqref{eqn_stability_coefficients} follow from
\eqref{eqn_negative_transverse} and \eqref{eqn_negative_second}.
For fixed $(p,q)\ne(0,0)$, let
$\gamma_{p,q}(h)=v(ph,t_*+qh)$.
Substituting $s=ph$ and $\tau=qh$ into
\eqref{eqn_loss_taylor} and \eqref{eqn_distance_taylor},
dividing both expansions by $h^2$, and taking their ratio
as $h \to 0$, we obtain 
\begin{equation}
\label{eqn_curve_coefficient}
\lim_{h\to0}
\frac{M(\lambda)-R_\lambda(\gamma_{p,q}(h))}
{\|\gamma_{p,q}(h)-u_\lambda\|^2}
=\frac{\alpha p^2+\beta q^2}{2p^2/n^2+2q^2/n^4}.
\end{equation}
This includes the asymmetric variation with $q=0$ and the symmetric
variation with $p=0$.

At the cube, these coefficients follow from the Hessian in
Remark~\ref{remark_cube_stability_comparison}.

The global lower bound must use distance to all eight maximizers as 
the other seven have zero deficit but positive distance to a fixed
$u_\lambda$.

\begin{corollary}
\label{cor_global_stability_proved_ranges}
For each fixed $\lambda>0$, positive constants $c_\lambda,C_\lambda$
can be computed from $\lambda$ and $t_\lambda$ so that, for every
$u\in S^2$,
\[
c_\lambda\,\dist(u,\mathcal U_\lambda)^2
\leq M(\lambda)-R_\lambda(u)
\leq C_\lambda\,\dist(u,\mathcal U_\lambda)^2.
\]
\end{corollary}

\begin{proof}
Recall $t_*,n,\alpha,\beta$ from Theorem~\ref{thm_general_stability}.
Let $v=u_\lambda$, $M=M(\lambda)$, $D(u)=L_\lambda(u)/4$,
$D_*=D(v)$, $W=2+\lambda$, $p=(\lambda,\lambda,1)$ and $N=p\cdot v$.
Thus $D(u)\leq W$ and $M=\pi N/D_*^2$.
Changing coordinate signs preserves roundness. We may therefore use
$x=(|u_1|,|u_2|,|u_3|)$, for which $v$ is a nearest maximizing direction,
and write $d=d_\lambda(u)=\|x-v\|$.

\emph{Upper bound for every direction.}
Let $\omega=(1,1,\lambda)$,
$A_i=\omega_i/\sqrt{1-v_i^2}$ and $k_i=p_i/v_i$.
At the maximizing direction $v$, the gradient of
$\pi(p\cdot u)/D(u)^2$ is parallel to $v$. This gives
$A_i=\kappa-D_*k_i/(2N)$ for a common constant $\kappa$.
Weighted Cauchy--Schwarz and $\sum_i A_i(1-v_i^2)=D_*$ give
\[
D(x)^2\leq D_*\sum_{i=1}^3 A_i(1-x_i^2)
=\frac{D_*^2}{2N}\left(N+\sum_{i=1}^3 k_ix_i^2\right).
\]
In the last equality, the terms containing $\kappa$ cancel since
$x$ and $v$ are unit vectors. Since $k_iv_i=p_i$ and
$\sum_i k_iv_i^2=N$, the denominator bound gives
\[
\frac{M-R_\lambda(u)}{M}
\leq1-\frac{2p\cdot x}{N+\sum_i k_ix_i^2}
=\frac{\sum_i k_i(x_i-v_i)^2}{N+\sum_i k_ix_i^2}
\leq\frac{k_+}{N+k_-}\,d^2,
\]
where $k_-=n\min\{\lambda,t_*^{-1}\}$ and
$k_+=n\max\{\lambda,t_*^{-1}\}$. Thus, we may take
\begin{equation}
\label{eqn_computable_upper}
C_\lambda=\frac{M k_+}{N+k_-}.
\end{equation}

\emph{Lower bound away from the maximizing directions.}
Fix $0<\varepsilon\leq1/n$ and let
$K_\varepsilon=\{u\in S^2:d_\lambda(u)\geq\varepsilon\}$.
We define two comparison directions by
\begin{equation}
\label{eqn_nearby_symmetric_directions}
\begin{aligned}
e&=\frac{(-t_*,-t_*,2)}{\sqrt2\,n},\qquad
v_\pm=\left(1-\frac{\varepsilon^2}{8}\right)v
\mathbin{\pm}\frac{\varepsilon}{2}
\sqrt{1-\frac{\varepsilon^2}{16}}\,e,\\
\Gamma_\varepsilon&=M-\max\{R_\lambda(v_-),R_\lambda(v_+)\}.
\end{aligned}
\end{equation}
These positive unit normals lie on either side of $v$ in the family
with the first two coordinates being equal, at distance $\varepsilon/2$.
Proposition~\ref{prop_unique_symmetric} gives $\Gamma_\varepsilon>0$.
We will prove that, on $K_\varepsilon$,
\begin{equation}
\label{eqn_computable_complement_bounds}
\begin{aligned}
0<\ell_\lambda(\varepsilon)
&\leq\Xi_\lambda(u):=
\frac{M-R_\lambda(u)}{d_\lambda(u)^2}\leq C_\lambda, 
    \qquad
\ell_\lambda(\varepsilon)
=\min\left\{\frac{\Gamma_\varepsilon}{2(1-1/n)},
\frac{\pi\lambda^3(\sqrt2-1)}{4nW^4}\right\}.
\end{aligned}
\end{equation}
Let $m=(x_1+x_2)/2$, $\bar x=(m,m,\sqrt{1-2m^2})$,
$r=\|\bar x-v\|$ and $\delta=|x_1-x_2|$. Then
\[
d^2\leq2(1-1/n),\qquad
\|x-\bar x\|\leq\delta\leq2m,\qquad
|m-1/n|\leq r/\sqrt2.
\]
The first inequality uses $v_i\geq1/n$ and $\sum_i x_i\geq1$.
The second uses $(\bar x_3)^2-x_3^2=\delta^2/2$.
For the averaging polynomial $P$ in \eqref{eqn_averaging_polynomial},
the nonnegative terms in \eqref{eqn_completed_square} give
$P(\lambda)\geq a_3\lambda^3=\lambda^3m\delta^2$.
Since $D(x),D(\bar x)\leq W$,
\begin{equation}
\label{eqn_quantitative_averaging_gap}
R_\lambda(\bar x)-R_\lambda(x)
=\frac{\pi P(\lambda)}{D(x)^2D(\bar x)^2}
\geq\frac{\pi\lambda^3m\delta^2}{W^4}.
\end{equation}
If $r\geq d/2$, then $\bar x$ is at least $\varepsilon/2$ from $v$.
Monotonicity on either side of the symmetric maximum in
Proposition~\ref{prop_unique_symmetric} gives
$M-R_\lambda(x)\geq M-R_\lambda(\bar x)\geq\Gamma_\varepsilon$.
The bound on $d^2$ gives the first term in $\ell_\lambda(\varepsilon)$.

If $r<d/2$, the triangle inequality gives $\delta>d/2$ and $d<4m$.
Also,
\[
\frac1n\leq m+\frac r{\sqrt2}
<m+\frac d{2\sqrt2}<(1+\sqrt2)m.
\]
Thus $m>(\sqrt2-1)/n$ and $\delta^2/d^2>1/4$.
Substituting into \eqref{eqn_quantitative_averaging_gap} gives the
second term in $\ell_\lambda(\varepsilon)$, proving
\eqref{eqn_computable_complement_bounds}.

\emph{Lower bound near the maximizing directions.}
Next, we find a radius within which Taylor's theorem gives a lower bound.
Set
\begin{equation}
\label{eqn_computable_radius}
\begin{aligned}
\mu&=\min\{\alpha n^2,\beta n^4\},\\
T&=MW^2(2+6\sqrt2\,n+12n^2)+\pi\sqrt{2\lambda^2+1},\\
\theta_0&=\min\left\{\frac1{2n},\frac{\mu D_*^2}{T}\right\},
\qquad \varepsilon_0=2\sin(\theta_0/2).
\end{aligned}
\end{equation}
Write nearby directions as $\gamma(\theta)=v\cos\theta+e_0\sin\theta$,
where $e_0$ is a unit vector perpendicular to $v$.
Since $v_i\geq1/n$ and $\|\gamma(\theta)-v\|\leq\theta$,
every coordinate of $\gamma$ is at least $1/(2n)$ for
$0\leq\theta\leq1/(2n)$. Thus
$f_i=\sqrt{1-\gamma_i^2}\geq1/(\sqrt2\,n)$.
The constants $K_i=1-v_i^2-e_{0,i}^2$ satisfy $0\leq K_i\leq f_i^2$,
and differentiation gives
\[
|f_i'|\leq1,\qquad
f_i''=\frac{K_i}{f_i^3}-f_i,\qquad
f_i'''=-\left(1+\frac{3K_i}{f_i^4}\right)f_i'.
\]
Hence $|f_i''|\leq\sqrt2\,n$ and $|f_i'''|\leq1+6n^2$.
Let $J(\theta)=M D(\gamma(\theta))^2-\pi p\cdot\gamma(\theta)$.
Then $J(\theta)=D(\gamma(\theta))^2(M-R_\lambda(\gamma(\theta)))$,
so a lower bound for $J$ yields one for the deficit.
The derivative estimates give $|J'''|\leq T$.
The Hessian in \eqref{eqn_full_hessian}, with the tangent lengths
in \eqref{eqn_chart_tangents}, gives
$J(0)=J'(0)=0$ and $J''(0)\geq\mu D_*^2$.
Taylor's theorem and the definition of $\theta_0$ imply
\[
J(\theta)\geq\frac{\mu D_*^2}{2}\theta^2
-\frac{T}{6}\theta^3
\geq\frac{\mu D_*^2}{3}\theta^2,
\qquad 
\mbox{where }
0\leq\theta\leq\theta_0.
\]
For $d\leq\varepsilon_0$, write $x=\gamma(\theta)$ with
$0\leq\theta\leq\theta_0$. Since $D(x)^2\leq W^2$ and
$d=2\sin(\theta/2)\leq\theta$, we obtain
$M-R_\lambda(u)\geq\mu D_*^2d^2/(3W^2)$.
For $0<\varepsilon\leq\varepsilon_0$, this covers $d<\varepsilon$,
while \eqref{eqn_computable_complement_bounds} covers $d\geq\varepsilon$.
Taking the smaller lower constant gives
\begin{equation}
\label{eqn_computable_lower}
c_\lambda=\min\left\{\frac{\mu D_*^2}{3W^2},
\ell_\lambda(\varepsilon)\right\}>0.\qedhere
\end{equation}
\end{proof}

The rational constants below satisfy the global deficit bounds in
Corollary~\ref{cor_global_stability_proved_ranges}.
To obtain a lower bound for every projection direction, we treat
the cases $d_\lambda(u)<\varepsilon$ and
$d_\lambda(u)\geq\varepsilon$ separately and take the smaller
of the resulting constants.
\begin{center}
\begin{tabular}{c|c|c|c}
$\lambda$ & $\varepsilon$ & $c_\lambda$ & $C_\lambda$\\ \hline
$1/2$ & \rule{0pt}{2.5ex} $0.0036$ & $9\times10^{-7}$ & $0.64$\\
$1$ & $0.0062$ & $2.5\times10^{-6}$ & $0.46$\\
$2$ & $0.0010$ & $2.9\times10^{-8}$ & $1.92$
\end{tabular}
\end{center}

For $\lambda=1/2,2$, $Q_\lambda$ is positive at the left
endpoint and negative at the right endpoint of the corresponding
interval below. Its unique zero therefore satisfies
\[
\begin{aligned}
1.21204498782664&<t_{1/2}<1.21204498782665,\\
3.17335550976750&<t_2<3.17335550976751,
\end{aligned}
\]
and $t_1=1$. Evaluating the formulas on these intervals,
rounding lower bounds down and upper bounds up, gives the table.
Each row satisfies
$\varepsilon/\sqrt{1-\varepsilon^2/4}\leq\theta_0$,
so $\varepsilon\leq\varepsilon_0$.
For the cube, \eqref{eqn_cube_global_bounds} gives a stronger
lower bound, and \eqref{eqn_computable_upper} gives the sharper
upper constant $\pi/(4\sqrt3)<0.46$.

\end{document}

%% file: fig_01.tex
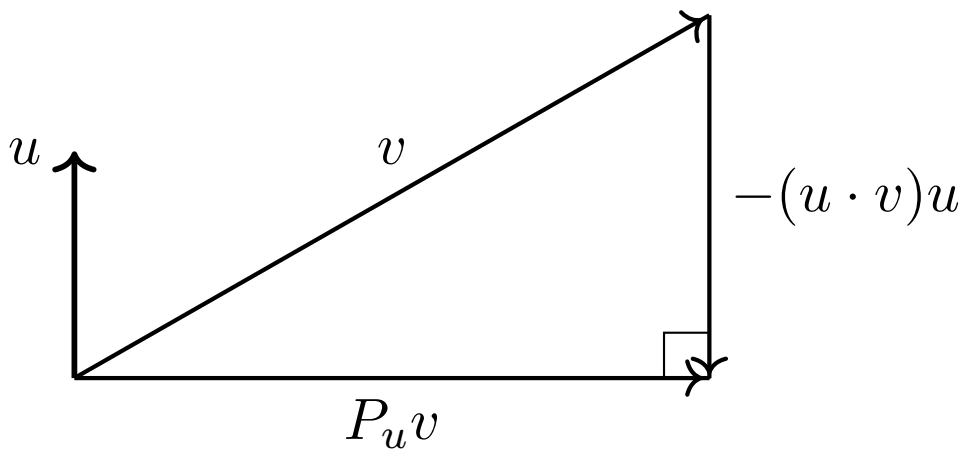
\begin{figure}[htbp]
    \centering
\begin{tikzpicture}[scale=0.6,decoration={
    markings,
    mark=at position 0.99 with {\arrow{>}}}]



\draw (6.5,0) rectangle (7,0.5);

\draw[thick,postaction={decorate}] (0,0) -- (7,0); 

\draw[thick,postaction={decorate}] (7,4) -- (7,0); 

\draw[thick,postaction={decorate}] (0,0) -- (7,4);

\node at (3.5,2.5) {$v$};

\draw[line width = 0.38mm,->] (0,0) -- (0,2.5);

\node at (-0.55,2.5) {$u$};

\node at (3.5,-0.5) {$P_u v$};

\node at (8.5,2) {$-(u\cdot v) u$};

\end{tikzpicture}

\caption{Orthogonal decomposition $v=P_uv+(u\cdot v)u$.
The projection $P_uv$ lies in the plane $H_u$, while the component
$(u\cdot v)u$ is perpendicular to $H_u$.}

    \label{fig_01}
\end{figure}

%% file: fig_02.tex
\begin{figure}[htbp]
    \centering
\begin{tikzpicture}[scale=0.6,decoration={
    markings,
    mark=at position 0.75 with {\arrow{>}}}]





\draw[thin,shade, left color=pink!15, right color=orange!40] ({3.25*sqrt(3)/2},1.625)  -- ({3.25*sqrt(3)/2},-1.625) -- (0,0) -- (0,3.25) -- ({3.25*sqrt(3)/2},1.625);

\draw[thin,shade, bottom color=purple!60, top color=pink!12] ({3.25*sqrt(3)/2},-1.625)  -- (0,-3.25) -- ({-3.25*sqrt(3)/2},-1.625) -- (0,0) -- ({3.25*sqrt(3)/2},-1.625);

\draw[thin,shade, left color=green!50, right color=blue!12] ({-3.25*sqrt(3)/2},-1.625)  -- ({-3.25*sqrt(3)/2},1.625) -- (0,3.25) -- (0,0) -- ({-3.25*sqrt(3)/2},-1.625);

\draw[thick]
    ({3.25*sqrt(3)/2},1.625)
    -- ({3.25*sqrt(3)/2},-1.625);

\draw[thick]
    ({-3.25*sqrt(3)/2},1.625)
    -- ({-3.25*sqrt(3)/2},-1.625);

\draw[thick]
    ({-3.25*sqrt(3)/2},1.625) -- (0,3.25);

\draw[thick]
    ({-3.25*sqrt(3)/2},-1.625) -- (0,-3.25);

\draw[thick]
    ({3.25*sqrt(3)/2},1.625) -- (0,3.25);

\draw[thick]
    ({3.25*sqrt(3)/2},-1.625) -- (0,-3.25);

\draw[thick, fill] (0.15,0) arc (0:360:1.5mm);

\node at (0.5,0.5) {$0$};

\draw[thick] (0,0) -- (0,3.25);

\draw[thick] (0,0) -- ({3.25*sqrt(3)/2},-1.625);

\draw[thick] (0,0) -- ({-3.25*sqrt(3)/2},-1.625);

\node at (0,3.75) {$P_{u_0}(1,1,-1)$};

\node at (4.75,-2) {$P_{u_0}(1,-1,1)$};

\node at (-4.75,-2) {$P_{u_0}(-1,1,1)$};

\end{tikzpicture}

\caption{The cube shadow along a body diagonal, subdivided into the
projections of the three faces incident to $(1,1,1)$. The opposite
vertices $(1,1,1)$ and $(-1,-1,-1)$ both project to the center.}

\label{fig_02}
\end{figure}
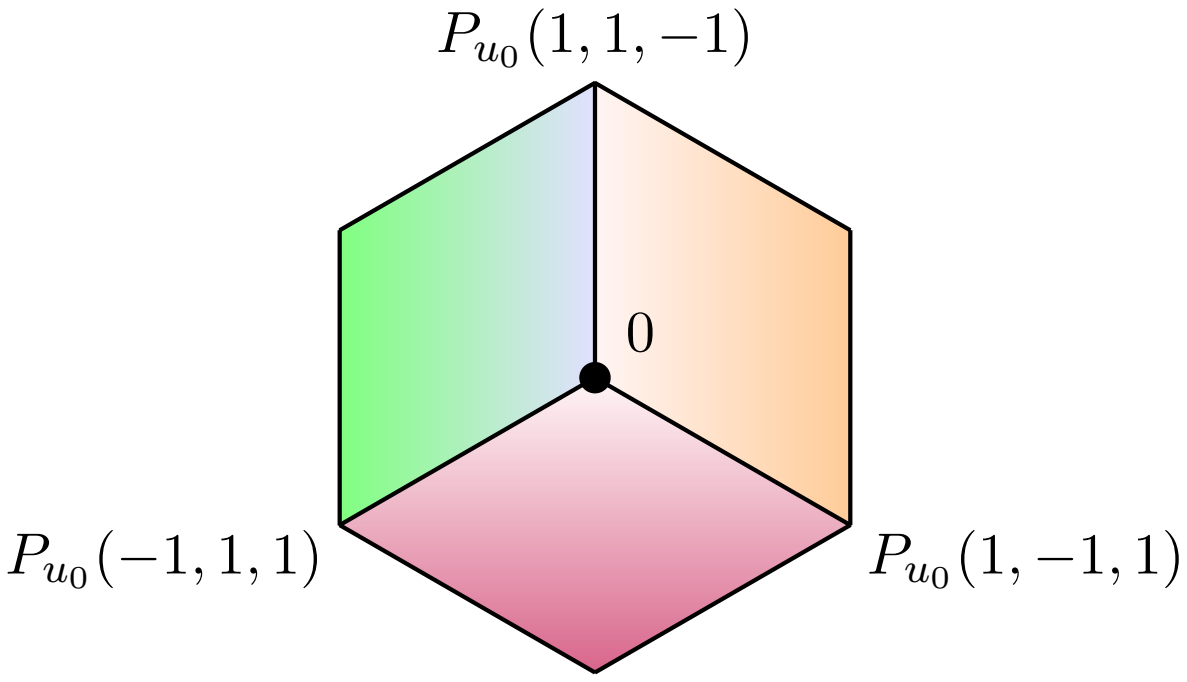